\documentclass[12pt]{amsart}

\usepackage{latexsym}
\usepackage{amsmath}
\usepackage{amsfonts}
\usepackage{amssymb}
\usepackage{geometry} 
\usepackage{graphicx,color}
\usepackage{epstopdf}
\usepackage{caption}
\usepackage{diagbox}
\usepackage{subfig}
\usepackage{bm}
\usepackage{algorithm}
\usepackage{algorithmic}
\usepackage{tikz}
\usetikzlibrary{arrows.meta}
\usepackage{latexsym}
\usepackage{multirow,float}
\usepackage{xfrac}
\usepackage{enumitem}
\usetikzlibrary{shapes.geometric, arrows}
\tikzstyle{startstop} = [rectangle, rounded corners, minimum width=3cm, minimum height=1cm,text centered, text width=5.5cm, draw=black]
\tikzstyle{arrow} = [thick,->,>=stealth]
\allowdisplaybreaks[4]

\newtheorem{theorem}{Theorem}[section]
\newtheorem{lemma}[theorem]{Lemma}
\newtheorem{corollary}[theorem]{Corollary}

\theoremstyle{definition}

\theoremstyle{remark}
\newtheorem{remark}[theorem]{Remark}

\numberwithin{equation}{section}

\DeclareMathOperator{\Div}{div}

\newcommand{\mce}{\mathcal{E}_h}
\newcommand{\mct}{\mathcal{T}_h}
\newcommand{\bW}{\bm W}
\newcommand{\ds}{\displaystyle}

\newcommand{\bcV}{{\boldsymbol{\mathcal{V}}}}

\newcommand{\bbp}{\mathbb{P}}
\newcommand{\bV}{\bm V}

\newcommand{\avg}[1]{\{{#1}\}}
\newcommand{\cQ}{\mathcal{Q}}
\newcommand{\bl}{\big\langle}
\newcommand{\br}{\big\rangle}

\newcommand{\nab}{\nabla}

\newcommand{\ol}{\overline}

\newcommand{\energy}[1]{{\left\vert\kern-0.25ex\left\vert\kern-0.25ex\left\vert #1 
   \right\vert\kern-0.25ex\right\vert\kern-0.25ex\right\vert}}
\def\bz{\bm{\zeta}}

\def\bn{\bm{n}}

\def\Ho{H^1_0(\Omega)}
\def\O{\Omega}
\def\Ome{\Omega}
\def\p{\partial}
\def\LT{{L^2(\O)}}

\def\cB{\mathcal{B}}
\def\cE{\mathcal{E}}
\def\cT{\mathcal{T}}

\def\H2{{H^2(\O)}}

\def\cV{\mathcal{V}}

\def\eps{\varepsilon}

\def\Heh{{H^1_\eps(\O;\mathcal{T}_h)}}
\def\Heb{{H^1_{\eps,\beta}(\O)}}

\def\l{\langle}
\def\r{\rangle}

\newcommand{\trinorm}[1]{%
  |\mkern-1.5mu|\mkern-1.5mu|
   #1
  |\mkern-1.5mu|\mkern-1.5mu|
}
\DeclareMathOperator*{\argmin}{argmin}

\begin{document}

\title[DWDG for an Elliptic Optimal Control Problem]{Dual-Wind Discontinuous Galerkin Method for an elliptic optimal control Problem with a convection-dominated state equation}

\author{Satyajith Bommana Boyana}
\address{Department of Applied Mathematics\\
Florida Polytechnic University\\
Lakeland, FL 33805}
\email{sbommanaboyana@floridapoly.edu}

\author{Thomas Lewis}
\address{Department of Mathematics and Statistics\\
The University of North Carolina at Greensboro\\
Greensboro, NC 27412}
\email{tllewis3@uncg.edu}

\author{Sijing Liu}
\address{Department of Mathematics\\
SUNY Polytechnic Institute\\
Utica, NY 13502}
\email{lius7@sunypoly.edu}

\author{Yi Zhang}
\address{Department of Mathematics and Statistics\\
The University of North Carolina at Greensboro\\
Greensboro, NC 27412}
\email{y\_zhang7@uncg.edu}

\date{\today}

\begin{abstract}
In this paper, we propose and analyze a dual-wind discontinuous Galerkin (DWDG) method for an elliptic optimal control problem governed by a convection-diffusion-reaction state equation in the convection-dominated regime. We discretize the first-order optimality system based on the DG finite element differential calculus framework, with a dual-wind discretization of the diffusion operator and an upwind DG discretization of the convection term. We prove well-posedness of the discrete system and derive quasi-optimal a priori error estimates in an energy norm. Numerical experiments are provided to support the theoretical results.
\end{abstract}

\maketitle

\section{Introduction}

PDE-constrained optimal control problems arise in applications such as fluid flow control, environmental modeling, and chemical process optimization \cite{Lions,Tro}. This paper is concerned with the case in which the state equation is convection dominated. In this regime, solutions may contain sharp boundary or interior layers, and the adjoint equation transports information in the opposite direction. These features make the numerical approximation of the optimality system delicate and call for discretizations that are stable while retaining accuracy in regions where the solution is smooth.

We consider an elliptic optimal control problem governed by a convection-diffusion-reaction equation. Let $\Omega$ be a bounded convex polygonal domain in $\mathbb{R}^2$, let $y_d \in \LT$ be a desired state, and let $\beta>0$ be a given regularization parameter. The objective is to find
\begin{equation}\label{optcon}
(\bar{y},\bar{u})=\argmin_{(y,u)\in K}\left [ \frac{1}{2}\|y-y_d\|^2_{\LT}+\frac{\beta}{2}\|u\|^2_{\LT}\right],
\end{equation}
where $K \subset H^1_0(\Omega)\times \LT$ and the weak form of the state equation is defined as
\begin{equation}\label{eq:stateeq}
a(y,v)=\int_{\Omega}uv \ dx \quad \forall v\in H^1_0(\Omega).
\end{equation}
Here, the bilinear form $a(\cdot,\cdot)$ is given by
\begin{equation}\label{eq:abilinear}
a(y,v)=\eps\int_{\Omega} \nabla y\cdot \nabla v\ dx+\int_{\Omega} (\bm{\zeta}\cdot\nabla y) v\ dx+\int_{\Omega} \gamma yv\ dx,
\end{equation}
where $\eps>0$ is the diffusion coefficient, $\bm{\zeta}\in [W^{1,\infty}(\Omega)]^2$ is the vector field, and $\gamma\in L_{\infty}(\Omega)$ is a nonnegative function. The convection-dominated regime is characterized by $\eps \ll \|\bm{\zeta}\|_{L_\infty(\Omega)}$. In this case, layers typically develop near boundaries or in the interior of the domain. Further, we assume
\begin{equation}\label{eq:advassump}
\gamma-\frac12\nabla\cdot \bm{\zeta} \ge\gamma_0>0,
\end{equation}
which ensures the coercivity of the bilinear form and, consequently, the well-posedness of the state equation \eqref{eq:stateeq}. The well-posedness of the optimal control problem \eqref{optcon}-\eqref{eq:stateeq} then follows from standard results for linear-quadratic elliptic optimal control problems (see \cite{Lions,Tro}).

Stabilized finite element methods are widely used for convection-dominated PDEs. These methods include streamline-upwind Petrov-Galerkin (SUPG) stabilization \cite{brooks1982streamline}, spurious-oscillations-at-layers-diminishing (SOLD) shock-capturing methods for layer-resolving convection-diffusion discretizations \cite{SOLD:john2007spurious,SOLD:john2008spurious}, local projection methods \cite{knobloch2009local,knobloch2010generalization}, edge-based stabilization mechanisms for convection-diffusion-reaction equations \cite{EDGESTAB:burman2004edge,EDGESTAB:barrenechea2017edge}, and monotone finite element methods \cite{xu1999monotone}. Extending these stabilized methods to PDE-constrained optimization is nontrivial because the adjoint equation has a reversed convection direction, and the state and adjoint state are coupled. Some existing work has addressed this issue \cite{OCP_wellposednes_becker2007optimal,jeong2026monotone}. It is well known that a straightforward extension of the aforementioned methods can result in suboptimal convergence rates in the interior, even when the solution is smooth, if the boundary conditions are imposed strongly \cite{heinkenschloss2010local}. In this regard, discontinuous Galerkin (DG) methods \cite{leykekhman2012local} are advantageous because the boundary conditions are imposed weakly. Optimal convergence rates in the interior have been observed when using DG methods \cite{leykekhman2012local,liu2024multigrid}.

The present work is based on the DG finite element differential calculus framework \cite{feng2016discontinuous} and the dual-wind discontinuous Galerkin (DWDG) method \cite{lewis2014convergence}. DWDG uses discrete left- and right-sided differential operators to mimic continuous differential calculus, and its analysis yields optimal convergence even in the absence of an explicit penalty term. This differs from standard DG methods where penalty terms are part of the discretization. The DWDG framework was later extended to obstacle-type problems and Hamilton-Jacobi equations \cite{lewis2020convergence,boyana2023convergence,feng2022dual}. Stability and convergence of DWDG discretizations of single convection-diffusion-reaction PDEs in the convection-dominated regime were established in \cite{boyana2024convergence}, and the first DWDG method for an elliptic optimal control problem, restricted to a purely diffusive state equation with control constraints, was developed in \cite{boyana2025convergence}. In this work, we extend the DWDG methodology to optimal control of convection-dominated state equations. The construction builds on the analysis in \cite{boyana2024convergence,liu2024multigrid,brenner2020multigrid}. To be specific, we follow the optimize-then-discretize approach and consider the optimality system. We eliminate the control and consider a reduced saddle-point system involving the state and the adjoint state. We then perform a change of variables to make the saddle-point system more balanced with respect to $\beta$ \cite{brenner2020multigrid,liu2024multigrid}. Next, we approximate the diffusion operator using DWDG and the convection term using a discrete divergence operator introduced in \cite{boyana2024convergence}. We then utilize the inf-sup result in \cite{brenner2020multigrid,liu2024multigrid} to prove the well-posedness of the DWDG discretization.

The main convergence result for the proposed DWDG discretization is established in an energy norm $\trinorm{\cdot}$. Informally, for fixed $\beta>0$, the main estimate has the form
\[
\trinorm{y-y_h} +\trinorm{p-p_h} \le C h^{r(\varepsilon,\boldsymbol{\zeta},\gamma)}.
\]
The exponent is $r=1$ in the diffusion-dominated regime, $r=\frac32$ in the convection-dominated regime, and $r=2$ in the reaction-dominated regime, which is similar to the results for single convection-dominated equations.


The remainder of the paper is organized as follows. 
Section 2 introduces the notation, function spaces, broken Sobolev spaces, mesh-dependent norms, and discrete differential operators used in the DG finite element differential calculus framework. 
Section 3 derives the continuous optimality system, presents the balanced saddle-point formulation, and states the regularity assumptions used in the analysis. 
Section 4 constructs the DWDG discretization of the saddle-point system and establishes its well-posedness through a discrete inf-sup condition. Section 5 develops the a priori error analysis and proves the regime-dependent convergence rates $O(h)$, $O(h^{3/2})$, and $O(h^2)$. Section 6 validates the theory through numerical experiments on smooth, boundary-layer, and interior-layer test problems. Section 7 concludes the paper by summarizing the results and outlining directions for future work.

\section{Notation and the DG Differential Calculus} 

In this section, we introduce the DG differential calculus framework (cf. \cite{feng2016discontinuous}) and the notations that will be used in the rest of the paper. Throughout the paper we will follow the standard notation for differential operators, function spaces, and norms that can be found, for example, in \cite{BS,Ciarlet}. We write $A\lesssim B$ if there exists a positive constant $C$, independent of the mesh size $h$ and the diffusion parameter $\varepsilon$, such that $A\le C B$. 

\subsection{DG operators}
Let $\mct$ denote a locally quasi-uniform  simplicial triangulation of $\O \subset \mathbb{R}^2$ with a mesh size $h :=  \max \limits_{T \in \mct} h_T$, where $h_T$ is the diameter of the simplex $T \in \mct$. Let $\mce := \bigcup \limits_{T \in \mct} \partial T$ be the set of all edges in $\mct$ and $\mce^B := \bigcup \limits_{T \in \mct} (\partial T \cap \partial \O)$ be the set of boundary edges in $\mct$.  
Moreover, denote $\mce^I := \mce \setminus \mce^B$ as the set of interior edges in $\mct$. We now define the following piecewise Sobolev spaces 
\begin{equation*}
\begin{aligned}
    W^{m,p}(\mct) &:= \{v : v \vert_T \in W^{m,p}(T) \quad \forall\ T \in \mct \},\\
    \bW^{m,p}(\mct)&:=\{\boldsymbol{v}: \boldsymbol{v} \vert_T \in W^{m,p}(T) \times W^{m,p}(T)  \quad \forall\ T \in \mct  \}.
\end{aligned}
\end{equation*}
We then denote 
\begin{equation}
    \cV_h:=W^{1,1}(\mct)\cap C^0(\mct)\quad \text{and}\quad \bcV_h:=\cV_h \times \cV_h.    
\end{equation}
We also define the following inner products,
\begin{equation}
        (v, w)_{\mct} := \sum \limits_{T \in \mct}\int_T v  w \hspace{0.025in} dx\quad\text{and}\quad \langle v, w \rangle_{\mathcal{S}_h} := \sum \limits_{e \in \mathcal{S}_h}\int_e v  w \hspace{0.025in} ds,
\end{equation}
where $\mathcal{S}_h$ is a subset of $\cE_h$.

Define the DG space
\begin{equation}\label{eq:dgspdef}
    V_h := \{v \in \LT: v \vert_T \in \bbp_1(T) \quad \forall\ T \in \mct \}
\end{equation}
and define $\bV_h:= V_h \times V_h$. Note that $V_h \subset \cV_h$ and $\bV_h \subset \bcV_h$. For each edge $e = \partial T^+ \cap \partial T^-$ with some $T^+$ and $T^-$ in $\cT_h$, we adopt the convention that the global numbering of $T^+$ is greater than that of $T^-$. 
This convention fixes a consistent orientation for the unit normal $\bn_e$.  
We define the jump and the average across an edge $e  \in \mce^I$ as follows:
\begin{align*}
    [v]|_e:= v^+ - v^-,\qquad \avg{v}|_e:= \frac12\big( v^+ + v^-\big)\qquad \forall \, v\in \cV_h,
\end{align*}
where $\ds v^{\pm} := v \vert_{T^{\pm}}$. If an edge $e \in \mce^B$, then define  
\begin{align*}
    [v]|_e:= v^+,\qquad \avg{v}|_e:= v^+ \qquad \forall \, v\in \cV_h.
\end{align*}
For an edge $e \in \mce^I$, set $\bn_e = (n_e^{(1)},n_e^{(2)})^t := \bn_{T^+} \vert_{e} = -\bn_{T^-} \vert_{e}$ as the unit normal vector. Given any $v \in \cV_h$, the trace operator $\mathcal{Q}_i^{\pm}$ on $e \in \mce^I$ in the direction $x_i$ $(i=1,2)$ is defined as follows:
\begin{align*}
    \mathcal{Q}_i^+(v) :=
            \begin{cases}
                v \vert_{T^+} , & n_e^{(i)} > 0\\
                v \vert_{T^-} , & n_e^{(i)} < 0\\
                \{v\}, & n_e^{(i)} = 0\\
            \end{cases}
            \hspace{.1in} \text{and} \quad
        \mathcal{Q}_i^-(v) :=
            & \begin{cases}
                v \vert_{T^-} , & n_e^{(i)} > 0\\
                v \vert_{T^+} , & n_e^{(i)} < 0\\
                \{v\}, & n_e^{(i)} = 0\\
            \end{cases}.
\end{align*}




 

\begin{figure}[ht]
\centering
\begin{tikzpicture}
\draw[thick] plot coordinates {(0,0) (3,0) (3,3) (0,3) (0,0)};
\draw[thick] plot coordinates {(3,3) (0,0) };

\draw[->] plot coordinates {(1.5,1.5) (1,2)};
\draw[dashed,->] plot coordinates {(1.5,1.5) (1,1.5)};
\draw[dashed,->] plot coordinates {(1.5,1.5) (1.5,2)};

\node at (0.8,2.2) {$\mathbf{n}_e$};
\node at (0.6,1.5) {$n^{(1)}_e$};
\node at (1.5,2.4) {$n^{(2)}_e$};

\node at (2.6,0.4) {$T^+$};
\node at (0.4,2.7) {$T^-$};
 
\end{tikzpicture}
\caption{Orientation of the unit normal $\bn_e$ 
between the neighboring elements $T^+$ and $T^-$ used to define the trace operators $\mathcal{Q}_i^{\pm}$} \label{figure:qoper}
\end{figure}
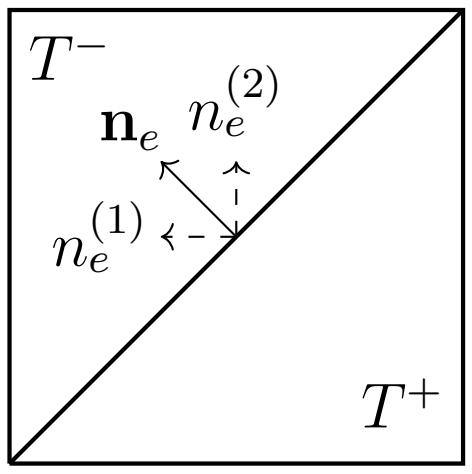

See Figure \ref{figure:qoper} for an example where $\mathcal{Q}_1^+(v)=v|_{T^-}$ and $\mathcal{Q}_2^+(v)=v|_{T^+}$. Alternatively, we can define $\mathcal{Q}_i^{\pm}(v) := \avg{v} \pm \frac12\text{sgn}(n_e^{(i)})[v]$, and hence the operators $\mathcal{Q}_i^+(v)$ and $\mathcal{Q}_i^-(v)$ can be interpreted as ``right'' and ``left'' limits in the $x_i$ direction on $e \in \mce^I$. For $e = \partial T^+ \cap \partial \O \in \mce^B$, we simply set $\mathcal{Q}_i^{\pm}(v) := v^+$.

Having defined the trace operators as above, for any $v \in \cV_h$ and a given $g \in L^1(\partial\O)$, we introduce the discrete partial derivatives  $\partial_{h,x_i}^{\pm}, \partial_{h,x_i}^{\pm,g}:\cV_h \rightarrow V_h (i = 1,2)$ as follows:
\begin{subequations}
    \begin{align}
        \bigl(\partial_{h,x_i}^\pm v,\varphi_h\bigr)_{\cT_h}
        &:= \bigl\langle \cQ_i^\pm (v) n^{(i)}, [\varphi_h] \bigr\rangle_{\mce}
        -\bigl(v, \partial_{x_i}\varphi_h \bigr)_{\cT_h}, \label{DGderivativedefinition:1}  \\
        \bigl(\partial_{h,x_i}^{\pm,g} v,\varphi_h\bigr)_{\cT_h}
        &:= \bigl\langle \cQ_i^\pm (v) n^{(i)}, [\varphi_h] \bigr\rangle_{\mce^I} + \bl g n^{(i)},\varphi_h\br_{\mce^B} 
        -\bigl(v, \partial_{x_i}\varphi_h \bigr)_{\cT_h} \label{DGderivativedefinition:2}
    \end{align}
\end{subequations}
for all $\varphi_h\in V_h$.
Accordingly, for any $v \in \cV_h$, the discrete gradient operators are defined as:
\begin{align*}
    \nab_h^\pm v = (\p_{h,x_1}^\pm v, \p_{h,x_2}^\pm v)\quad \text{and} \quad\nab_{h,g}^{\pm} v = (\p_{h,x_1}^{\pm,g} v, \p_{h,x_2}^{\pm,g} v).
\end{align*}
We define the average operators $\overline{\partial}_{h,x_i} v$, $\overline{\partial}_{h,x_i}^{g} v$, $\overline{\nab}_h v$, and $\overline{\nab}_{h,g} v$ as follows,
\begin{align*}
    &\overline{\partial}_{h,x_i} v := \frac12 (\partial_{h,x_i}^+ v + \partial_{h,x_i}^- v),  &&\overline{\partial}^g_{h,x_i} v := \frac12 (\partial_{h,x_i}^{+,g} v + \partial_{h,x_i}^{-,g} v), \\
    &\overline{\nab}_h v := \frac12 (\nab^+_ h v + \nab^-_h v),  &&\overline{\nab}_{h,g} v := \frac12 (\nab_{h,g}^+ v + \nab_{h,g}^- v).
\end{align*}
Similarly, we can also define the discrete divergence operators $\Div_h^{\pm}, \overline{\Div}_h: \bcV_h\rightarrow V_h$ as follows,
\begin{equation}\label{eq:divdef}
    \Div_h^{\pm}\mathbf{v}=\sum_{i=1}^2\partial^{\pm}_{h,x_i}v^{(i)}\quad\text{and}\quad\overline{\Div}_h\mathbf{v}=\frac12(\Div_h^{+}\mathbf{v}+\Div_h^{-}\mathbf{v}).
\end{equation}

We recall only the notation and definitions needed to state the method. The main properties of the DG differential operators, including discrete integration-by-parts identities, consistency relations, and stability estimates, are available in \cite{feng2016discontinuous,lewis2014convergence,boyana2024convergence}. In the present paper these properties enter through the established continuity, coercivity, and approximation estimates quoted in Section~\ref{sec:dwdg}. 

\section{Continuous Problem}
Let $W^{m,p}(\O)$ denote the set of all functions that are in $L^p(\O)$ whose weak derivatives up to order $m$ also belong to $L^p(\O)$. We denote $H^m(\O) := W^{m,2}(\O)$ when $p=2$. Let $W^{m,p}_0(\O)$ be the set of functions in $W^{m,p}(\O)$ with vanishing traces up to order $m-1$ on $\partial\O$, and let $H^m_0(\O) = W^{m,2}_0(\O).$ 
It is known \cite{Lions,Tro} that the solution of \eqref{optcon}-\eqref{eq:stateeq} satisfies the optimality system
\begin{subequations}\label{eq:sp}
\begin{alignat}{3}
a(q,\bar{p})&=(\bar{y}-y_d,q)_\LT \quad &&\forall q\in H^1_0(\Omega),\\
\bar{p}+\beta\bar{u}&=0,\label{eq:sp2}\\
a(\bar{y},z)&=(\bar{u},z)_\LT \quad &&\forall z\in H^1_0(\Omega),
\end{alignat}
\end{subequations}
where $\bar{p}$ denotes the adjoint state. Eliminating the control variable $\bar{u}$ via \eqref{eq:sp2}, following \cite{hinze2005variational}, gives the saddle-point system
\begin{subequations}\label{eq:osp}
\begin{alignat}{2}
-(\bar{y},q)_\LT+a(q,\bar{p})&=-(y_d,q)_\LT \quad &&\forall q\in H^1_0(\Omega),\label{eq:ospdual}\\
\beta a(\bar{y},z)+(\bar{p},z)_\LT&=0 \quad &&\forall z \in H^1_0(\Omega).\label{eq:osp2}
\end{alignat}
\end{subequations}

We observe that the formulation \eqref{eq:osp} is not balanced with respect to the parameter $\beta$, as it appears only in \eqref{eq:osp2}. We then introduce the change of variables
\begin{equation}\label{eq:CV}
\bar{p}=\beta^{\frac{1}{4}}\tilde{p}\quad\text{and}\quad
\bar{y}=\beta^{-\frac{1}{4}}\tilde{y}.
\end{equation}
This transformation gives the following equivalent balanced saddle-point problem 
\begin{subequations}\label{subeq:BSPP}
\begin{alignat}{3}
-(\tilde{y},q)_\LT+\beta^{\frac{1}{2}}a(q,\tilde{p})
&=-\beta^{\frac{1}{4}}(y_d,q)_\LT
&\qquad&\forall q\in \Ho,\label{eq:BSPP1}\\
\beta^{\frac{1}{2}}a(\tilde{y}, z)+(\tilde{p},z)_\LT&=0
&\qquad& \forall z\in \Ho.\label{eq:BSPP2}
\end{alignat}
\end{subequations}

We rewrite \eqref{subeq:BSPP} in a concise form
\begin{equation}\label{eq:conciseform}
\mathcal{B}((\tilde{p},\tilde{y}),(q,z))=-\beta^{\frac14}(y_d,q)_\LT \quad \quad \forall (q,z)\in H^1_0(\Omega)\times H^1_0(\Omega),
\end{equation}
where
\begin{equation}\label{bilinear}
\mathcal{B}((p,y),(q,z))=\beta^\frac12a(q,p)-(y,q)_\LT+(p,z)_\LT+\beta^\frac12 a(y,z).
\end{equation}
Finally, let $\|p\|_{H^1_{\eps,\beta}(\Omega)}$ be defined by
\begin{equation}\label{eq:enorm}
\|p\|^2_{H^1_{\eps,\beta}(\Omega)}=\beta^\frac12\Big(\eps|p|^2_{H^1(\Omega)}+\|p\|^2_{\LT}\Big)+\|p\|^2_{\LT}.
\end{equation}
\begin{remark}
The change of variables \eqref{eq:CV} is a standard, though not essential, technique \cite{brenner2020multigrid,gaspoz2020quasi,gong2022optimal,liu2024multigrid}. It helps define the energy norm \eqref{eq:enorm} by balancing $\beta$ in both the state and adjoint state equations. Specifically, the first two terms in \eqref{eq:enorm} correspond to the terms $\beta^{1/2} a(\cdot,\cdot)$ in \eqref{subeq:BSPP}, while the last $L^2$ term in \eqref{eq:enorm} corresponds to the $(\cdot,\cdot)_{L^2(\Omega)}$ terms in \eqref{subeq:BSPP}.
\end{remark}

We have the following lemmas regarding the bilinear form $\cB$ with respect to the norm $\|\cdot\|_\Heb$. The proofs can be found in \cite{liu2024multigrid}.

\begin{lemma}\label{lem:continuous}
We have
\begin{equation}\label{cont}
\mathcal{B}((p,y),(q,z))\lesssim \frac{1}{\sqrt{\eps}}(\|p\|^2_\Heb+\|y\|^2_\Heb)^{\frac{1}{2}}(\|q\|^2_\Heb+\|z\|^2_\Heb)^{\frac{1}{2}}
\end{equation}
for any $(p,y), (q,z)\in H^1_0(\Omega)\times H^1_0(\Omega).$
\end{lemma}


\begin{lemma}\label{lem:l2}
We have
\begin{equation}
\sup_{(q,z)\in H^1_0(\Omega)\times H^1_0(\Omega)}\frac{\mathcal{B}((p,y),(q,z))}{(\|q\|^2_\Heb +\|z\|^2_\Heb)^\frac{1}{2}}\gtrsim (\|p\|^2_\Heb +\|y\|^2_\Heb)^\frac{1}{2}
\end{equation}
for any $(p,y) \in H^1_0(\Omega)\times H^1_0(\Omega).$
\end{lemma}


\begin{remark}
    According to the standard saddle point theory \cite{Bab,Brezzi}, Lemma \ref{lem:continuous} and Lemma \ref{lem:l2} guarantee the well-posedness of problem \eqref{eq:conciseform}. Note that Lemmas \ref{lem:continuous} and \ref{lem:l2} are used only to establish the well-posedness of the continuous problem \eqref{eq:conciseform}. Analogous discrete norms and properties will be introduced to handle the discrete problem discussed in the next section, since discontinuous Galerkin methods are nonconforming and the continuous properties cannot be applied directly.
\end{remark}

The following regularity result (cf. \cite{leykekhman2012local}) on convex domains holds.

\begin{lemma}\label{h2}
The solution $(\tilde{p},\tilde{y})$ of \eqref{eq:conciseform} belongs to $H^2(\O)\times H^2(\O)$ and we have
\begin{equation}\label{eq:regularity}
\eps^{\frac32}\|\tilde{p}\|_{H^2(\Omega)}+\eps^{\frac32}\|\tilde{y}\|_{H^2(\Omega)}\le C_{\beta}\|y_d\|_{\LT},
\end{equation}
where $C_\beta$ depends on the regularization parameter $\beta$.
\end{lemma}
\begin{remark}
    Since we focus on the convection-dominated regime in this work, we only include the dependence on $\eps$ in the regularity result. Note that the dependence on $\beta$ can also be established (cf. \cite{brenner2020multigrid}). A direct consequence of \eqref{eq:regularity} is that the solution $(\bar{p},\bar{y})$ to \eqref{eq:osp} also belongs to $H^2(\O)\times H^2(\O)$ for convex domains.
\end{remark}

\section{Dual-wind Discontinuous Galerkin Methods}\label{sec:dwdg}
In this section, we introduce the DWDG method for \eqref{eq:conciseform}, which is based on the methods proposed and developed in \cite{boyana2024convergence} for single convection-diffusion-reaction equations. We omit some of the proofs and derivations and refer the reader to \cite{boyana2024convergence,lewis2014convergence,liu2024multigrid} for further details.

The DWDG method for \eqref{eq:conciseform} is to find $(\tilde{p}_h,\tilde{y}_h)\in V_h\times V_h$ such that
\begin{equation}\label{eq:dg}
\mathcal{B}_h((\tilde{p}_h,\tilde{y}_h),(q,z))=-\beta^{\frac14} (y_d,q)_\LT \quad \quad \forall (q,z)\in V_h\times V_h,
\end{equation}
where
\begin{equation}\label{eq:dgbilinear}
\mathcal{B}_h((p,y),(q,z))=\beta^\frac12a_h(q,p)-(y,q)_\LT+(p,z)_\LT+\beta^\frac12a_h(y,z).
\end{equation}
The bilinear form $a_h(\cdot,\cdot)$ is defined by
\begin{equation}\label{eq:ahdef}
    a_h(v,w)=\eps a_h^{d}(v,w)+a^{upw}_h(v,w)\quad\forall v,w\in V_h,
\end{equation}
where
\begin{equation}\label{eq:dwdgbilinearsip}
\begin{aligned}
    a_h^d(v,w):=\frac12\left[(\nabla^+_{h,0}v,\nabla^+_{h,0}w)_{\cT_h}+(\nabla^-_{h,0}v,\nabla^-_{h,0}w)_{\cT_h}\right]+\l\frac{\sigma_e}{h_e}[v],[w]\r_{\cE_h}
\end{aligned}
\end{equation}
is the bilinear form of the DWDG methods for the diffusion component of $a(\cdot,\cdot)$ and 
\begin{equation}\label{eq:ardef}
         a^{upw}_h(v,w):=a^{ar}_h(v,w)+\l \frac12|\bm{\zeta}\cdot\bn|[v],[w]\r_{\cE^I_h}
\end{equation} 
is the  bilinear form for the convection-reaction component of $a(\cdot,\cdot)$ (cf. \cite{boyana2024convergence}).
Here the bilinear form $a^{ar}_h(\cdot,\cdot)$ is defined as
\begin{equation}\label{eq:discretebi}
    a^{ar}_h(v,w)=(\overline{\Div}_h(\bz v),w)_{\cT_h}+((\gamma-\nabla\cdot\bz)v,w)_\LT+\int_{\partial\O^-}|\bm{\zeta}\cdot\bn| v\ \!w\ \! ds, 
\end{equation}
where $\partial\O^- := \{ x \in \partial \O: \bm{\zeta} \cdot \bm{n} < 0 \}$ is the inflow boundary. 

\begin{remark}
Note that the scheme \eqref{eq:ardef} is equivalent to the following (cf. \cite[Remark 3.3]{boyana2024convergence}) standard upwind DG scheme,
\begin{equation}\label{eq:ardefeq}
\begin{aligned}
    a^{upw}_h(v,w)&=\sum_{T\in\mathcal{T}_h}(\bz\cdot\nabla v+\gamma v, w)_T-\sum_{e\in\cE^I_h}(\bn\cdot\bz[v],\{w\})_e\\
    &\quad + \int_{\partial \Omega^-} |\bz\cdot\bn| \, v w \, ds  +\sum_{e\in\cE^I_h}\frac12 (|\bm{\zeta}\cdot\bn|[v],[w])_e.
\end{aligned}
\end{equation}    
\end{remark}


In order to analyze the scheme \eqref{eq:dg}, we introduce the following discrete analogue of the continuous energy norm \eqref{eq:enorm}. Define the norm $\trinorm{\cdot}$ as
\begin{equation}\label{eq:hbhnorm}
  \trinorm{v}^2=\beta^\frac12\|v\|^2_{1,\eps}+\|v\|^2_\LT,
\end{equation}
for the norm $\|\cdot\|_{1,\eps}$ (cf. \cite{di2011mathematical}) defined by
\begin{equation}\label{eq:hbhnorm0}
  \|v\|_{1,\eps}^2:=\|v\|^2_{\Heh}=\eps\|v\|^2_{d}+\|v\|^2_{upw},
\end{equation}
where 
\begin{equation}\label{eq:hbhnorm1}
   \|v\|_d^2:=\frac12(\|\nabla^+_{h,0}v\|_{\LT}^2+\|\nabla^-_{h,0}v\|_{\LT}^2)+\sum_{e\in\cE_h}\frac{\sigma_e}{h_e}\|[v]\|_{L^2(e)}^2,
\end{equation}
and
\begin{equation}\label{eq:hbhnorm2}
  \|v\|_{upw}^2=\tau_c^{-1}\|v\|^2_{\LT}+\int_{\partial\O}\frac12|\bz\cdot\bn|v^2\ \!ds+\sum_{e\in\cE_h^I}\int_e\frac12|\bz\cdot\bn|[v]^2\ \!ds.
\end{equation}
Here we define $\tau_c$ as the following (cf. \cite{di2011mathematical}):
\begin{equation}\label{eq:tc}
    \tau_c=\frac{1}{\max(\|\gamma\|_{\infty},\ |\bm{\zeta}|_{1,\infty})}.
\end{equation}

The parameter $\sigma_e$ in \eqref{eq:dwdgbilinearsip} is the diffusive jump-penalty parameter. In the DWDG discretization, the diffusion operator is controlled through the left- and right-sided discrete gradients, For simplicity, we only consider $\sigma_e>0$ in the following analysis. The penalty-free choice $\sigma_e=0$ is also admissible but requires a more delicate argument \cite{lewis2023consistency,lewis2014convergence}, so we omit this case from the analysis.  Since the present work focuses on the convection-dominated regime, where $\varepsilon$ is small and the diffusion contribution is weighted by $\varepsilon$, the numerical influence of this diffusive penalty is expected to be limited. This is also reflected in the numerical experiments, where both $\sigma_e=0$ and $\sigma_e=5$ are tested.

\begin{remark}
   Note that \eqref{eq:hbhnorm} has the same structure as \eqref{eq:enorm}. Here $\|v\|_{1,\eps}$ represents the $\eps$-dependent $H^1$-like norm where $\|v\|_d$ represents the diffusion part and $\|v\|_{upw}$ represents the convection-reaction part. The constant $\tau_c$ defined in \eqref{eq:tc} is introduced to treat the reaction-dominated case.
\end{remark}

\subsection{The properties of $a_h(\cdot,\cdot)$}\label{sec:ah}
Let $V=\Ho\cap H^2(\O)$. It is known \cite{feng2016discontinuous} that
        \begin{alignat}{3}
            a^d_h(w,v)&\lesssim\|w\|_{d}\|v\|_{d}&&\quad \forall w,v\in V+V_h,\label{eq:ahsipcont}\\  
            a^d_h(v,v)&=\|v\|^2_{d}&&\quad\forall v\in V_h.\label{eq:ahsipcoer}
        \end{alignat}
We also have \cite{boyana2024convergence,di2011mathematical,liu2024multigrid}
\begin{equation}\label{eq:arcoer}
    a^{upw}_h(v,v)\gtrsim \min(1,\gamma_0\tau_c)\|v\|^2_{upw} \quad\forall v\in V_h.
\end{equation}
Let $\pi_h: V\rightarrow V_h$ be the $L^2$ orthogonal projection operator.  
One can obtain (cf. \cite[Lemma 2.30]{di2011mathematical})
\begin{equation}\label{eq:ahboundstar}
    a_h^{upw}(w-\pi_hw,v)\lesssim \|w-\pi_hw\|_{upw,*}\|v\|_{upw}\quad \forall w\in V, v\in V_h,
\end{equation}
for a stronger norm $\|\cdot\|_{upw,*}$ defined by
\begin{equation}\label{eq:arsnorm}
    \|v\|_{upw,*}^2:=\|v\|_{upw}^2+\sum_{T\in\cT_h}\|\bm{\zeta}\|_{0,\infty}\|v\|^2_{L^2(\partial T)}.
    \end{equation}
Note that the following is also true,
\begin{equation}\label{eq:ahboundstard}
    a_h^{upw}(v,w-\pi_hw)\lesssim\|w-\pi_hw\|_{upw,*}\|v\|_{upw}\quad \forall w\in V, v\in V_h.
\end{equation}
\begin{remark}
    The estimate \eqref{eq:ahboundstard} cannot be obtained from \eqref{eq:ahboundstar} due to the nonsymmetry of $a_h^{upw}$. Nevertheless, the same technique used to derive \eqref{eq:ahboundstar} (cf. \cite[Lemma 2.30]{di2011mathematical}) can be utilized to prove \eqref{eq:ahboundstard}.
\end{remark}
Note that one of the major difficulties in analyzing convection-dominated problems is that one cannot control the convection term by the diffusion term, and hence one should not expect continuity and coercivity of the bilinear form, either at the continuous or the discrete level, to be independent of $\eps$ simultaneously. Specifically, using the discrete norm $\|\cdot\|_{1,\eps}$, one can establish a coercivity result for $a_h(\cdot,\cdot)$ that is independent of $\eps$. However, one cannot establish a continuity result for $a_h(\cdot,\cdot)$ in $\|\cdot\|_{1,\eps}$ that is independent of $\eps$ (see \eqref{cont} for an analogue at the continuous level). This difficulty can be overcome by the properties \eqref{eq:ahboundstar} and \eqref{eq:ahboundstard} (cf. \cite{di2011mathematical}). These are sufficient for the purpose of analyzing the discrete problem.
It then follows from \eqref{eq:ahsipcont}-\eqref{eq:ahboundstard} that 
\begin{alignat}{3}
            a_h(w-\pi_hw,v)&\lesssim\|w-\pi_hw\|_{1,\eps,*}\|v\|_{1,\eps}&&\quad \forall w\in V, v\in V_h,\label{eq:ahcontf}\\  
            a_h(v,w-\pi_hw)&\lesssim\|w-\pi_hw\|_{1,\eps,*}\|v\|_{1,\eps}&&\quad \forall w\in V, v\in V_h,\label{eq:ahcontb}\\  
            a_h(v,v)&\gtrsim \min(1,\gamma_0\tau_c)\|v\|^2_{1,\eps}&&\quad\forall v\in V_h,\label{eq:ahcoer}
        \end{alignat}
where the norm 
\begin{equation}\label{eq:hstarnorm}
    \|\cdot\|^2_{1,\eps,*}=\eps\|\cdot\|_d^2+\|\cdot\|_{upw,*}^2.
\end{equation} 

\subsection{The properties of $\cB_h$}


With the properties of $a_h(\cdot,\cdot)$ at hand, we derive the following properties of $\cB_h$.

\begin{lemma}[Inf-sup]\label{lem:bhinfsup}
    We have 
    \begin{equation}\label{eq:bhwposed}
\begin{aligned}
  \trinorm{p_h}&+\trinorm{y_h}\\
  &\lesssim \frac{1}{\min(1,\gamma_0\tau_c)}\sup_{(q_h,z_h)\in V_h\times V_h}\frac{\mathcal{B}_h((p_h,y_h),(q_h,z_h))}{\trinorm{q_h}+\trinorm{z_h}}\quad\forall(p_h,y_h)\in V_h\times V_h.
  \end{aligned}
\end{equation}
\end{lemma}

\begin{proof}
    We have, by \eqref{eq:dgbilinear}, \eqref{eq:ahcoer} and a direct calculation, for any $(p_h,y_h)\in V_h\times V_h$,
\begin{equation}\label{eq:bhcoer1}
\begin{aligned}
  \mathcal{B}_h&((p_h,y_h),(p_h-y_h,p_h+y_h))\\
  &=\beta^\frac12a_h(p_h,p_h)+(p_h,p_h)_\LT+(y_h,y_h)_\LT+\beta^\frac12a_h(y_h,y_h)\\
  &\gtrsim\min(1,\gamma_0\tau_c)\big(\trinorm{p_h}^2+\trinorm{y_h}^2\big)
\end{aligned}
\end{equation}
and
\begin{equation}\label{eq:bhcoer2}
  \trinorm{p_h-y_h}^2+\trinorm{p_h+y_h}^2=2(\trinorm{p_h}^2+\trinorm{y_h}^2)
\end{equation}
by the parallelogram law.
The result follows from \eqref{eq:bhcoer1} and \eqref{eq:bhcoer2}.
\end{proof}

As discussed in Section \ref{sec:ah}, we need a stronger norm to establish a continuity result. Define the norm
\begin{equation}\label{eq:tristarnorm}
    \trinorm{v}^2_*=\beta^\frac12\|v\|^2_{1,\eps,*}+\|v\|^2_\LT.
\end{equation}

\begin{lemma}[Continuity]\label{lem:bhcont}
   We have, for any $(p,y)\in V\times V$ and $(q_h,z_h)\in V_h\times V_h$,
\begin{equation}\label{eq:bhcont}
\begin{aligned}
    &\cB_h((p-\pi_h p,y-\pi_hy),(q_h,z_h))\\
    &\lesssim (\trinorm{p-\pi_hp}_*+\trinorm{y-\pi_hy}_*)(\trinorm{q_h}+\trinorm{z_h}).
\end{aligned}
\end{equation}
\end{lemma}

\begin{proof}
    It follows from \eqref{eq:hbhnorm}, \eqref{eq:ahcontf}, \eqref{eq:ahcontb}, and \eqref{eq:arsnorm} that, for any $(p,y)\in V\times V$ and $(q_h,z_h)\in V_h\times V_h$,
\begin{equation}
\begin{aligned}
    &\cB_h((p-\pi_h p,y-\pi_hy),(q_h,z_h))\\
    &=\beta^\frac12a_h(q_h,p-\pi_hp)-(y-\pi_hy,q_h)_\LT+(p-\pi_hp,z_h)_\LT\\
    &\quad+\beta^\frac12a_h(y-\pi_hy,z_h)\\
    &\lesssim \beta^\frac12\|p-\pi_hp\|_{1,\eps,*}\|q_h\|_{1,\eps}+\|y-\pi_hy\|_\LT\|q_h\|_\LT\\
    &\hspace{1cm}+\|p-\pi_hp\|_\LT\|z_h\|_\LT+\beta^\frac12\|y-\pi_hy\|_{1,\eps,*}\|z_h\|_{1,\eps}\\
    &\lesssim (\trinorm{p-\pi_hp}_*+\trinorm{y-\pi_hy}_*)(\trinorm{q_h}+\trinorm{z_h}).
\end{aligned}
\end{equation}
\end{proof}

\begin{remark}
    Lemmas \ref{lem:bhinfsup} and \ref{lem:bhcont} are consequences of the properties of $a_h(\cdot,\cdot)$. Note that the discrete problem \eqref{eq:dg} is well-posed under the standard saddle point theory \cite{Brezzi,Bab,xu2003some}. The idea of using the inf-sup condition \eqref{eq:bhwposed} was proposed in \cite{brenner2020multigrid} and provides an approach for estimating the state and adjoint state simultaneously. However, the challenges again lie in the continuity result. To overcome this difficulty, we introduce another norm $\trinorm{\cdot}_*$ to establish a weaker continuity result on orthogonal subscales, which is sufficient for the analysis.
\end{remark}

\subsection{Consistency}

The DWDG method for the convection-reaction term is consistent while the DWDG method for the diffusion term is not consistent (cf. \cite{lewis2014convergence,boyana2024convergence}) in the following sense. Let $y$ be the solution to \eqref{eq:stateeq} and $y_h$ be the corresponding DWDG solution, we have \cite[Section 4.1]{boyana2024convergence}
\begin{equation}\label{eq:dwdgconsis}
    a_h(y-y_h,z_h)=-\eps\l \{\overline{\nabla}_{h,g}y-\nabla y\}\cdot\bn,[z_h]\r_{\cE_h}\quad\forall z_h\in V_h.
\end{equation}
\begin{lemma}\label{lem:consistency}
Let $(\tilde{p},\tilde{y})$ be the solution to \eqref{eq:conciseform} and $(\tilde{p}_h,\tilde{y}_h)$ be the solution to \eqref{eq:dg}. We have
    \begin{equation}\label{eq:go}
\begin{aligned}
    \cB_h((\tilde{p}-\tilde{p}_h,&\tilde{y}-\tilde{y}_h),(q_h,z_h))=-\beta^\frac12\eps\l \{\overline{\nabla}_{h,g}\tilde{p}-\nabla \tilde{p}\}\cdot\bn,[q_h]\r_{\cE_h}\\
    &-\beta^\frac12\eps\l \{\overline{\nabla}_{h,g}\tilde{y}-\nabla \tilde{y}\}\cdot\bn,[z_h]\r_{\cE_h} \quad \forall(q_h,z_h)\in V_h\times V_h.
\end{aligned}
\end{equation}
\end{lemma}
\begin{proof}
    The result follows from \eqref{bilinear}, \eqref{eq:dgbilinear} and \eqref{eq:dwdgconsis} immediately.
\end{proof}

\section{Convergence Analysis of DWDG Methods}

In this section, we establish concrete error estimates for the DWDG method \eqref{eq:dg}, especially in the convection-dominated regime.

\subsection{Preliminary estimates}

For $T\in\mathcal{T}_h$ and $v\in H^{1+s}(T)$ where $s\in(\frac12,1]$, the following trace inequalities with scaling are standard (cf. \cite[Lemma 7.2]{ern2017finite} and \cite[Proposition 3.1]{ciarlet2013analysis}),
    \begin{align}
         \|v\|_{L^2(\partial T)}&\le C(h_T^{-\frac12}\|v\|_{L^2(T)}+h_T^{s-\frac12}|v|_{H^s(T)}),\label{eq:traceinq}\\
         \|\nabla v\|_{L^2(\partial T)}&\le C(h_T^{-\frac12}\|\nabla v\|_{L^2(T)}+h_T^{s-\frac12}|\nabla v|_{H^s(T)}).\label{eq:traceinq1}
    \end{align}

We then have the following standard projection estimate \cite{BS}. By \eqref{eq:traceinq}, \eqref{eq:traceinq1} and a standard inverse inequality, we obtain
\begin{equation}\label{eq:projesti}
  \|z-\pi_hz\|_{\LT}+h\|z-\pi_hz\|_d\lesssim h^2\|z\|_{H^2(\O)}\quad\forall z\in V.
\end{equation}
It follows from \eqref{eq:hbhnorm2} that
\begin{equation}\label{eq:projestiar}
    \|z-\pi_hz\|_{upw}\lesssim (\tau_c^{-\frac12}h^2+\|\bm{\zeta}\|_{0,\infty}^\frac12h^{\frac32})\|z\|_{H^2(\O)}\quad\forall z\in V.
\end{equation}
Combining \eqref{eq:projesti} and \eqref{eq:projestiar} and the definition \eqref{eq:hbhnorm}, we obtain
\begin{equation}\label{eq:projecttrinorm}
\trinorm{z-\pi_hz}\lesssim \Big(\beta^\frac14(\eps^\frac12+\|\bm{\zeta}\|^{\frac12}_{0,\infty}h^\frac12+\tau_c^{-\frac12}h)h+h^2\Big)\|z\|_{H^2(\O)}.
\end{equation}

\subsection{Concrete estimates for \eqref{eq:dg}}

\begin{theorem}\label{thm:dgesti}
    Let $(\tilde{p},\tilde{y})$ be the solution to \eqref{eq:conciseform} and $(\tilde{p}_h,\tilde{y}_h)$ be the solution to \eqref{eq:dg}. We have, 
    \begin{equation}\label{eq:dgesti}
    \begin{aligned}
        \trinorm{\tilde{p}-\tilde{p}_h}&+\trinorm{\tilde{y}-\tilde{y}_h}\\
        &\lesssim C_\dagger\Big(\beta^\frac14(\eps^\frac12+\|\bm{\zeta}\|^{\frac12}_{0,\infty}h^\frac12+\tau_c^{-\frac12}h)h+h^2\Big)(\|\tilde{p}\|_{H^2(\O)}+\|\tilde{y}\|_{H^2(\O)}),
    \end{aligned}
    \end{equation}
     where $C_\dagger=1+\frac{1}{\min(1,\gamma_0\tau_c)}$. 
\end{theorem}

\begin{proof}
    It follows from \eqref{eq:bhwposed} and \eqref{eq:go} that, for all $(p_h,y_h)\in V_h\times V_h$, 
\begin{equation}\label{eq:err1}
\begin{aligned}
  &\trinorm{p_h-\pi_h\tilde{p}}+\trinorm{y_h-\pi_h\tilde{y}}\\
  &\lesssim \frac{1}{\min(1,\gamma_0\tau_c)}\sup_{(q,z)\in V_h\times V_h}\frac{|\mathcal{B}_h((p_h-\pi_h\tilde{p},y_h-\pi_h\tilde{y}),(q,z))|}{\trinorm{q}+\trinorm{z}}\\
  &\le\frac{1}{\min(1,\gamma_0\tau_c)}\sup_{(q,z)\in V_h\times V_h}\frac{|\mathcal{B}_h((\tilde{p}-\pi_h\tilde{p},\tilde{y}-\pi_h\tilde{y}),(q,z))|}{\trinorm{q}+\trinorm{z}}\\
  &\quad+\frac{1}{\min(1,\gamma_0\tau_c)}\sup_{(q,z)\in V_h\times V_h}\frac{|\cB_h((p_h-\tilde{p},y_h-\tilde{y}),(q,z))|}{\trinorm{q}+\trinorm{z}}\\
  &=T_1+T_2.
  \end{aligned}
\end{equation}
For $T_1$, it follows from \eqref{eq:bhcont} that,
\begin{equation}
    |T_1|\lesssim \frac{1}{\min(1,\gamma_0\tau_c)}\bigg(\trinorm{\tilde{p}-\pi_h\tilde{p}}_*+\trinorm{\tilde{y}-\pi_h\tilde{y}}_*\bigg).
\end{equation}
We estimate the term $\trinorm{\tilde{p}-\pi_h\tilde{p}}_*$. The corresponding term involving $\tilde{y}$ is treated identically. Combining \eqref{eq:hstarnorm}, \eqref{eq:traceinq}, \eqref{eq:projesti}, and \eqref{eq:projestiar}, we obtain
\begin{equation}\label{eq:epsapprox}
\begin{aligned}
    &\trinorm{\tilde{p}-\pi_h\tilde{p}}^2_*\\
    &=\beta^\frac12\Big(\eps\|\tilde{p}-\pi_h\tilde{p}\|^2_d+\|\tilde{p}-\pi_h\tilde{p}\|^2_{upw}+\sum_{T\in\cT_h}\|\bm{\zeta}\|_{0,\infty}\|\tilde{p}-\pi_h\tilde{p}\|^2_{L^2(\partial T)}\Big)\\
    &\quad+\|\tilde{p}-\pi_h\tilde{p}\|^2_\LT\\
    &\lesssim \Big(\beta^\frac12(\eps +\|\bm{\zeta}\|_{0,\infty}h+\tau_c^{-1}h^2)h^2+h^4\Big)\|\tilde{p}\|^2_{H^2(\Omega)}.
\end{aligned}
\end{equation}
For $T_2$, it follows from \eqref{eq:go} and \cite[(4.31)-(4.33)]{lewis2020convergence} that, 
\begin{equation}\label{eq:t2esti}
\begin{aligned}
    |T_2|&=\frac{1}{\min(1,\gamma_0\tau_c)}\sup_{(q,z)\in V_h\times V_h}\frac{\beta^\frac12\eps\l \{\overline{\nabla}_{h,g}\tilde{p}-\nabla \tilde{p}\}\cdot\bn,[q]\r_{\cE_h}+\beta^\frac12\eps\l \{\overline{\nabla}_{h,g}\tilde{y}-\nabla \tilde{y}\}\cdot\bn,[z]\r_{\cE_h}}{\trinorm{q}+\trinorm{z}}\\
    &\lesssim \frac{1}{\min(1,\gamma_0\tau_c)}\sup_{(q,z)\in V_h\times V_h}\frac{\beta^\frac14\eps^\frac12h\|\tilde{p}\|_{H^2(\O)}\trinorm{q}+\beta^\frac14\eps^\frac12h\|\tilde{y}\|_{H^2(\O)}\trinorm{z}}{\trinorm{q}+\trinorm{z}}\\
    &\lesssim \frac{1}{\min(1,\gamma_0\tau_c)}\beta^\frac14\eps^\frac12h(\|\tilde{p}\|_{H^2(\O)}+\|\tilde{y}\|_{H^2(\O)}).
\end{aligned}
\end{equation}
It follows from \eqref{eq:err1}, \eqref{eq:epsapprox}, \eqref{eq:t2esti}, \eqref{eq:projecttrinorm} and the triangle inequality that
\begin{equation}
\begin{aligned}
     \trinorm{\tilde{p}-\tilde{p}_h}&+\trinorm{\tilde{y}-\tilde{y}_h}\\
        &\lesssim C_\dagger\Big(\beta^\frac14(\eps^\frac12+\|\bm{\zeta}\|^{\frac12}_{0,\infty}h^\frac12+\tau_c^{-\frac12}h)h+h^2\Big)(\|\tilde{p}\|_{H^2(\O)}+\|\tilde{y}\|_{H^2(\O)}).
\end{aligned}
\end{equation}
\end{proof}

\begin{remark}\label{remark:main result}
    Theorem \ref{thm:dgesti} indicates that our DG method has the following convergence rates,
    \begin{equation}\label{eq:convergencerate}
          \trinorm{\tilde{p}-\tilde{p}_h}+\trinorm{\tilde{y}-\tilde{y}_h}\le\left\{\begin{array}{ll}
              O(\beta^\frac14h+h^2)\quad\quad&\text{if \eqref{eq:stateeq} is diffusion-dominated}\\
              \\
              O(\beta^\frac14h^\frac32+h^2)\quad\quad&\text{if \eqref{eq:stateeq} is convection-dominated}\\
              \\
              O(\beta^\frac14h^2+h^2)\quad\quad&\text{if \eqref{eq:stateeq} is reaction-dominated}
          \end{array}\right..
\end{equation}

Here, roughly speaking, the problem \eqref{eq:stateeq} is diffusion-dominated when the term $\eps^\frac12 h$ is the largest among the terms involving $\bm{\zeta}$ and $\tau_c$, convection-dominated when $\|\bm{\zeta}\|^{\frac12}_{0,\infty}h^\frac32$ is dominant, and reaction-dominated when $\tau_c^{-\frac12}h^2$ is the leading term. The purpose of \eqref{eq:convergencerate} is to compare with classical results in the literature \cite{leykekhman2011commutative,rooscdr}. Indeed, if $\beta$ is taken to be a fixed constant, then \eqref{eq:convergencerate} gives an $O(h)$ convergence rate in the energy norm for the diffusion-dominated regime, an $O(h^\frac32)$ rate for the convection-dominated regime, and an $O(h^2)$ rate for the reaction-dominated regime, which agrees with well-known results. A more precise classification of these regimes is typically based on quantities such as the P{\' e}clet number and the Damk{\" o}hler number, which are beyond the scope of the present analysis. We omit the details here.
\end{remark}

\begin{remark}\label{remark-eps}
    Note that $\|\tilde{p}\|_{H^2(\O)}=O(\eps^{-\frac32})$ and $\|\tilde{y}\|_{H^2(\O)}=O(\eps^{-\frac32})$ (see Lemma~\ref{h2} and \cite[Theorem 2.2]{heinkenschloss2010local}). Consequently,  when $\eps \le h$ and the exact solution develops sharp layers, the estimate \eqref{eq:dgesti} becomes less informative. 
    In addition, $C_\dagger$ depends on the data of the state equation only through the dimensionless ratio $\gamma_0\tau_c=\gamma_0/\max(\|\gamma\|_{\infty},|\bm{\zeta}|_{1,\infty})$. In particular, $C_\dagger$ is independent of $\eps$ and $h$, and it is unchanged if $\gamma$ and $\bm{\zeta}$ are scaled by the same factor, so it does not depend on the size of the convection and reaction coefficients. If $\gamma_0\ge c_0\max(\|\gamma\|_{\infty},|\bm{\zeta}|_{1,\infty})$ for some $c_0>0$, then $C_\dagger\le 1+1/\min(1,c_0)$. For constant $\bm{\zeta}$ and $\gamma$, as in all examples of Section~6, $\gamma_0\tau_c=1$ and hence $C_\dagger=2$. We keep this constant in the statement of the theorem to make explicit the dependence of the estimate \eqref{eq:dgesti} on the data of the state equation.
\end{remark}

\subsection{Concrete estimates for the unscaled problem \eqref{eq:osp}}

The error estimates for the original saddle point problem \eqref{eq:osp} are a direct consequence of Theorem \ref{thm:dgesti} due to the change of variables \eqref{eq:CV}. We first define the following DWDG method for \eqref{eq:osp}. Find $(\bar{p}_h,\bar{y}_h)\in V_h\times V_h$, such that
\begin{equation}\label{eq:conciseformd}
\mathcal{\bar{B}}_h((\bar{p}_h,\bar{y}_h),(q,z))=-(y_d,q)_\LT \quad \quad \forall (q,z)\in V_h\times V_h,
\end{equation}
where the bilinear form $\mathcal{\bar{B}}_h$ is defined as 
\begin{equation}\label{eq:dgobilinear}
\mathcal{\bar{B}}_h((p,y),(q,z))=a_h(q,p)-(y,q)_\LT+(p,z)_\LT+\beta a_h(y,z).
\end{equation}
We then have the following corollary.

\begin{corollary}
    Let $(\bar{p},\bar{y})$ be the solution to \eqref{eq:osp} and $(\bar{p}_h,\bar{y}_h)$ be the solution to \eqref{eq:conciseformd}. We have, 
    \begin{equation}\label{eq:dgesti2}
    \begin{aligned}
        &\beta^{-\frac14}\trinorm{\bar{p}-\bar{p}_h}+\beta^\frac14\trinorm{\bar{y}-\bar{y}_h}\\
        &\lesssim C_\dagger\Big(\beta^\frac14(\eps^\frac12+\|\bm{\zeta}\|^{\frac12}_{0,\infty}h^\frac12+\tau_c^{-\frac12}h)h+h^2\Big)(\beta^{-\frac14}\|\bar{p}\|_{H^2(\O)}+\beta^{\frac14}\|\bar{y}\|_{H^2(\O)}),
    \end{aligned}
    \end{equation}
     where $C_\dagger=1+\frac{1}{\min(1,\gamma_0\tau_c)}$. 
\end{corollary}


\begin{remark}
    We could also consider the following more general problem. Let $(p,y)\in H^1_0(\Omega)\times H^1_0(\Omega)$ satisfy
\begin{equation}\label{eq:general}
\mathcal{B}((p,y),(q,z))=(f,q)_\LT+(g,z)_\LT\quad \quad \forall (q,z)\in H^1_0(\Omega)\times H^1_0(\Omega),
\end{equation}
where $(f,g)\in \LT\times \LT$ and $\mathcal{B}$ is defined in \eqref{bilinear}. 
The DWDG method for \eqref{eq:general} is to find $(p_h,y_h)\in V_h\times V_h$ such that
\begin{equation}\label{eq:dgprob}
\mathcal{B}_h((p_h,y_h),(q,z))=(f,q)_\LT+(g,z)_\LT\quad \quad \forall (q,z)\in V_h\times V_h,
\end{equation}
where $\cB_h$ is defined in \eqref{eq:dgbilinear}.
This problem is quite useful when we include an additional forcing term in the state equation \eqref{eq:stateeq} and construct exact solutions for numerical experiments. The analysis for \eqref{eq:conciseform} can also be extended to \eqref{eq:dgprob}.
\end{remark}

\section{Numerical experiments}

We now present numerical experiments for the DWDG approximation of the reduced saddle-point problem. In all examples, the computational domain is a rectangle, the meshes are uniform triangulations obtained by subdividing each rectangular cell into two triangles, and the discrete space $V_h$ consists of piecewise linear discontinuous functions. Unless stated otherwise, we set $\beta=1$ and choose the data in the right-hand side of \eqref{eq:dgprob} by the method of manufactured solutions, so that the exact state and adjoint state are known. The convection field, reaction coefficient, and exact solutions are specified separately in each example.

Throughout we take $\eps = 10^{-9}$, so that $\eps \ll h$ on every mesh below and the computations are in the convection-dominated regime. Errors are reported in the $L^2$ norm, the convection-diffusion energy norm $\|\cdot\|_{1,\eps}$, and the DWDG energy norm $\energy{\cdot}$. We compare $\sigma_e=0$ with the penalized choice $\sigma_e=5$ in the diffusion discretization. This comparison is included to illustrate that the dual-wind formulation remains stable without an explicit penalty parameter, while the penalized variant gives similar behavior in the tests considered here.

For smooth solutions, global errors are computed on the whole domain. For the boundary-layer and interior-layer examples, the global estimates can be strongly affected by unresolved layers by Remark~\ref{remark-eps}, and the corresponding global a priori bound is then less informative. Therefore, in addition to global errors, we also report errors on interior subdomains away from the layers in order to examine the local behavior of the scheme. 

\subsection{Example 1 (Smooth Solutions \cite{liu2024multigrid})} \label{cdocp:ex1}
\par For this example, we employ the proposed DG scheme \eqref{eq:dg} to numerically solve the problem \eqref{eq:conciseform}  over the domain $[0,1]^2$. The parameters used in this computation are set as $\eps = 10^{-9}$, $\bm \zeta = [1,0]^t$, and $\gamma = 1$. The right-hand side data is constructed using \eqref{subeq:BSPP}, with the exact solutions defined as $\ol{p} = \sin{(2\pi x_1)}\sin{(2\pi x_2)}$ and $\ol{y} = x_1\;(1-x_1)\;x_2\;(1-x_2)$.
\par
\begin{figure}[h]
    \centering
    \caption{Example \ref{cdocp:ex1}: $\bar{p}$ (left) and $\bar{p}_h$ (right) for $h = \sfrac{1}{128}$.}
    \label{sec:numresults:ex6.1:figure-adj}
    \begin{minipage}{.365\textwidth}
    \hspace{-0.7in}
      \includegraphics[width=1.30\linewidth]{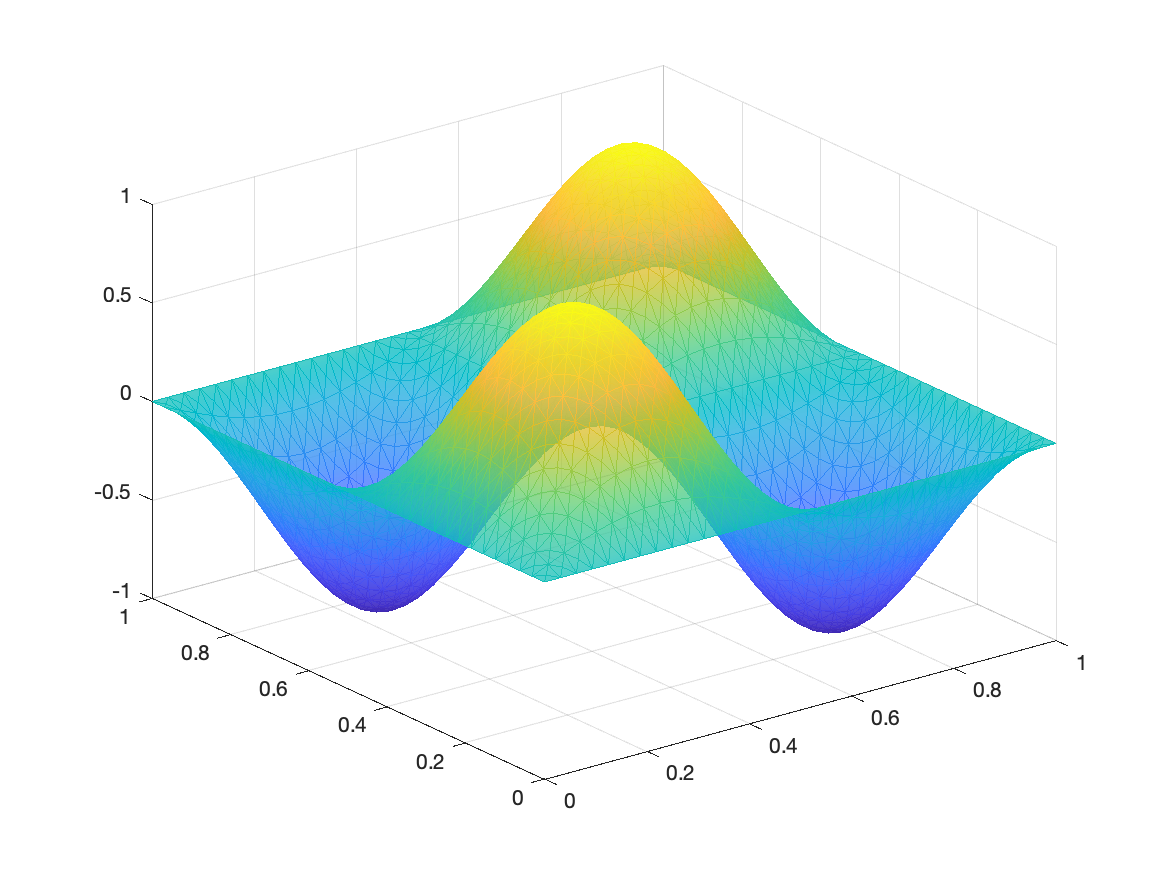}
    \end{minipage}%
    \begin{minipage}{.365\textwidth}
    \centering
      \includegraphics[width=1.30\linewidth]{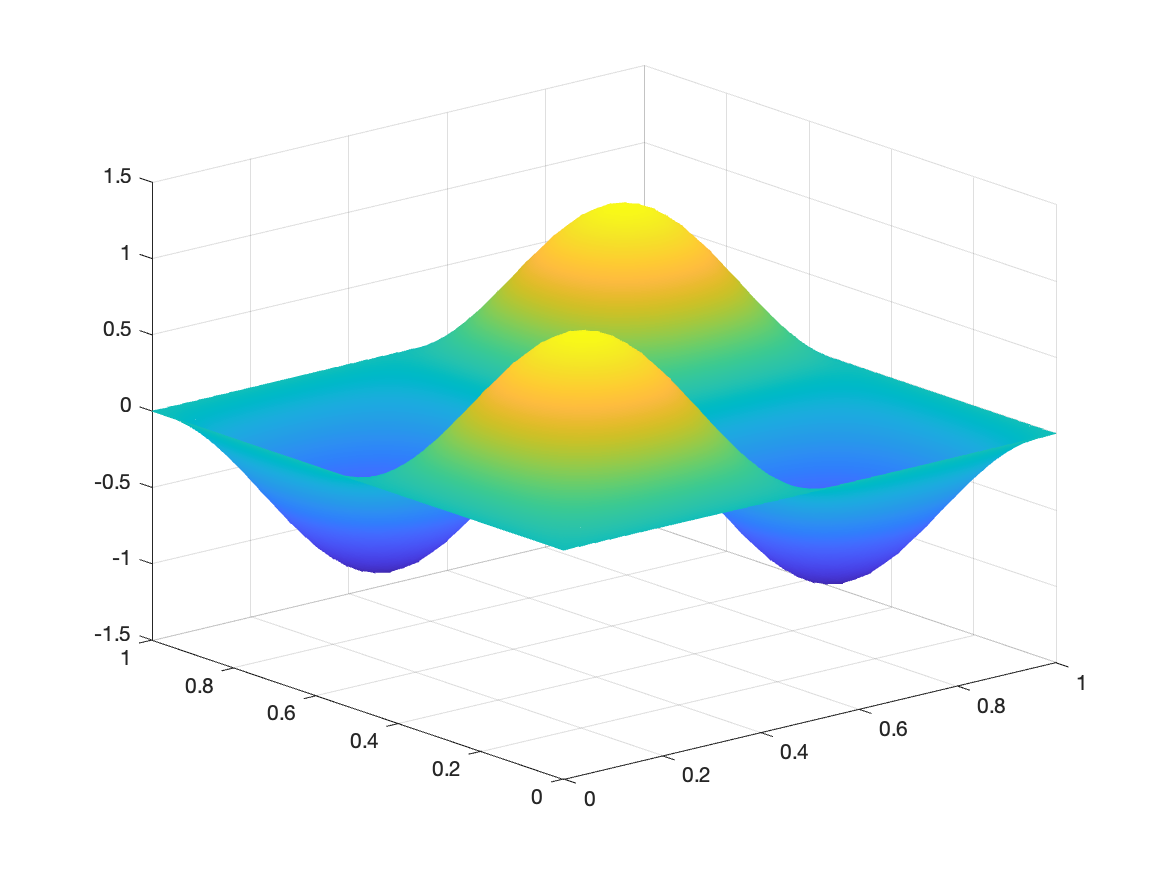}
    \end{minipage}
\end{figure}

\begin{figure}[h]
    \centering
    \caption{Example \ref{cdocp:ex1}: $\bar{y}$ (left) and $\bar{y}_h$ (right) for $h = \sfrac{1}{128}$.}
    \label{sec:numresults:ex6.1:figure-state}
    \begin{minipage}{.365\textwidth}
    \hspace{-0.7in}
      \includegraphics[width=1.30\linewidth]{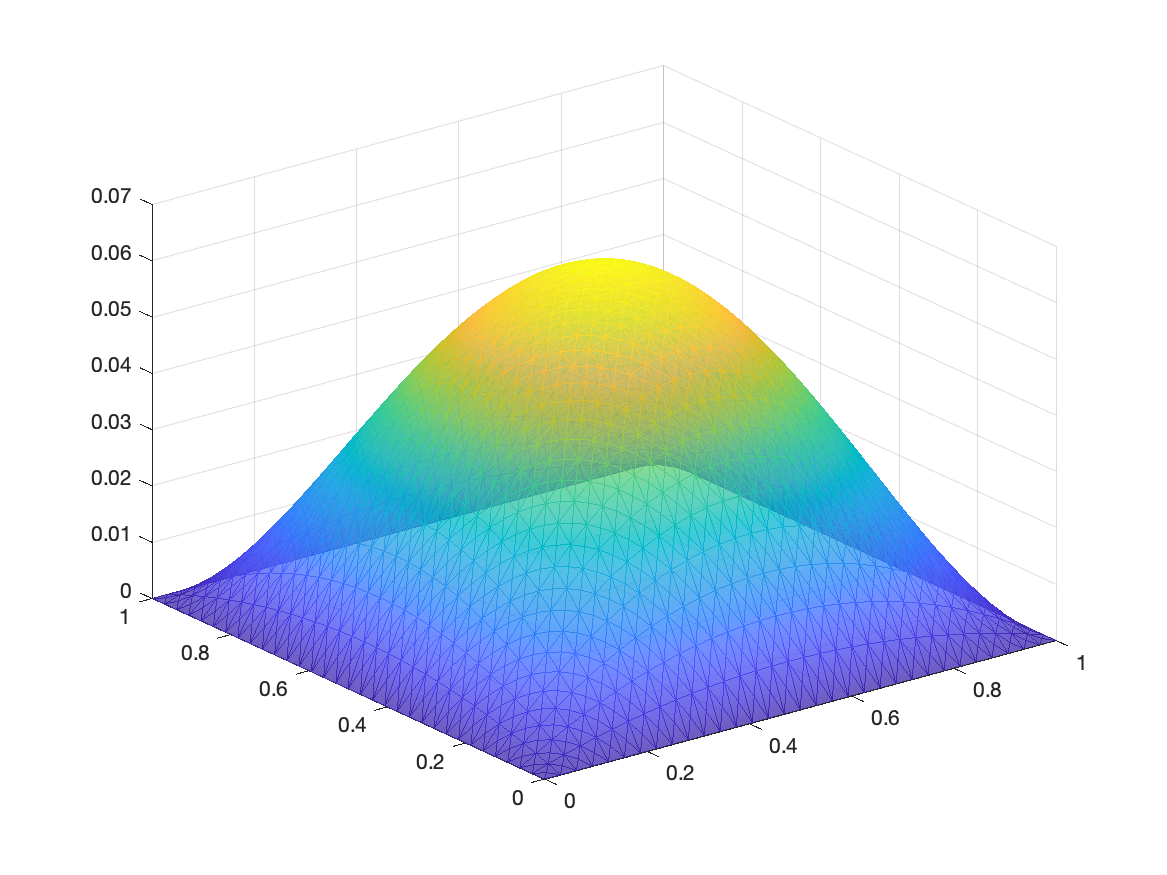}
    \end{minipage}%
    \begin{minipage}{.365\textwidth}
    \centering
      \includegraphics[width=1.30\linewidth]{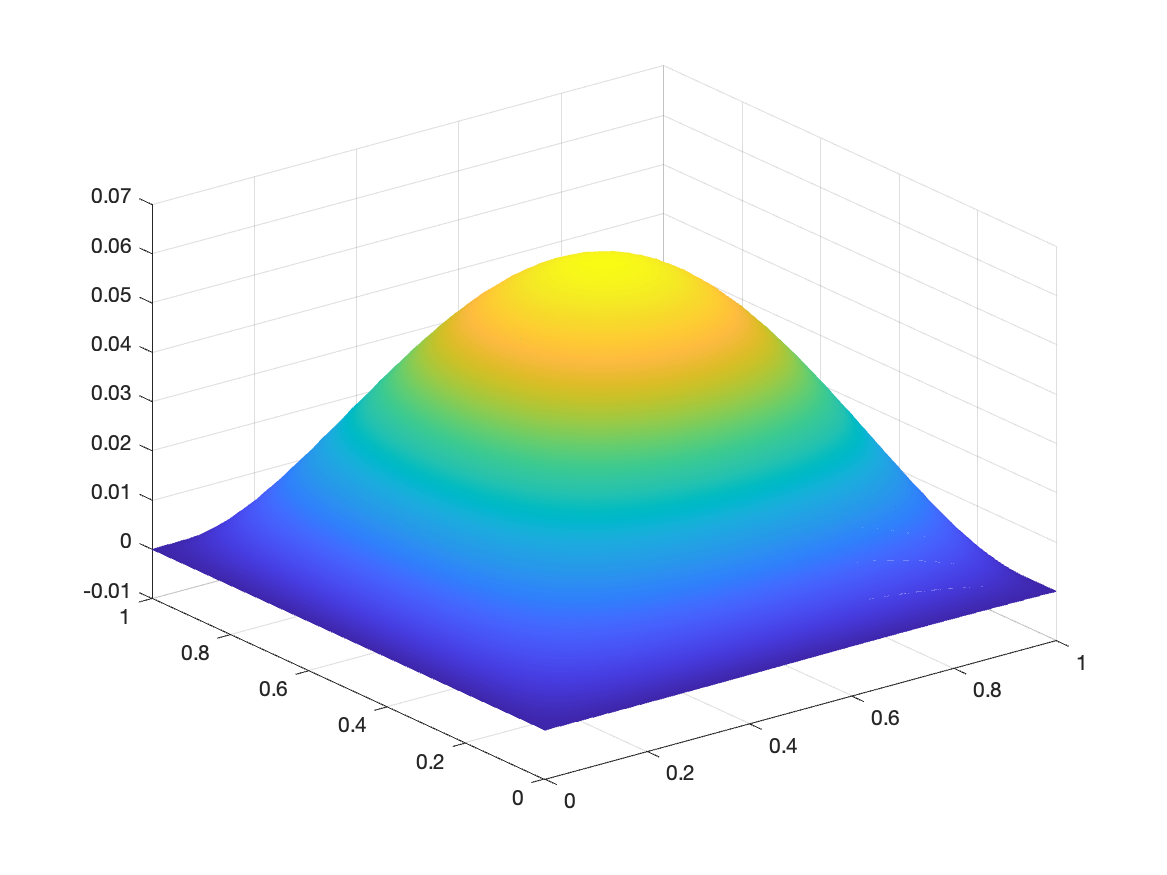}
    \end{minipage}
\end{figure}

 Figures \ref{sec:numresults:ex6.1:figure-adj} and \ref{sec:numresults:ex6.1:figure-state} present the exact solutions $\ol{p}$ and $\ol{y}$ along with the corresponding numerical solutions $\ol{p}_h$ and $\ol{y}_h$.

\par In Tables \ref{sec:numresults:ex6.1:phtable-global} and \ref{sec:numresults:ex6.1:yhtable-global}, we observe that the numerical method achieves a convergence rate of $O(h^2)$ in the $L^2$ norm and a convergence rate of $O(h^{\frac32})$ in the $\energy{\cdot}$ norm. Since the diffusive penalty enters the energy norm weighted by $\eps = 10^{-9}$, near-identical columns in Tables \ref{sec:numresults:ex6.1:phtable-global} and \ref{sec:numresults:ex6.1:yhtable-global} for $\sigma_e = 0$ and $\sigma_e = 5$ are physically expected. 

\begin{table}[h]
    \centering
    \begin{tabular}{|c|c|cc|cc|cc|}
        \hline
        \multicolumn{1}{|c|}{}  
        & \multicolumn{1}{c|}{}
        & \multicolumn{2}{c|}{$\|\cdot\|_{L^2}$}
        & \multicolumn{2}{c|}{$\|\cdot\|_{1,\eps}$}
        & \multicolumn{2}{c|}{$\energy{\cdot}$}\\
        & $h$ & Error & Rate & Error & Rate & Error & Rate \\ 
        \hline
        \multirow{6}{*}{$\sigma_e=0$} 
        & 1/2 & 2.53e-01 & - & 6.23e-01 & - &  6.73e-01 & -      \\
        & 1/4 & 1.23e-01 & 1.04 & 2.29e-01 & 1.45 &  2.60e-01 & 1.37      \\
        & 1/8 & 5.09e-02 & 1.27 & 1.90e-01 & 0.27 &  1.97e-01 & 0.40      \\
        & 1/16 & 1.33e-02 & 1.94 & 6.81e-02 & 1.48 &  6.94e-02 & 1.50      \\
        & 1/32 & 3.39e-03 & 1.97 & 2.41e-02 & 1.49 &  2.43e-02 & 1.51      \\
        & 1/64 & 8.55e-04 & 1.99 & 8.51e-03 & 1.50 &  8.55e-03 & 1.50      \\
        \hline
        \hline
            \multirow{6}{*}{$\sigma_e=5$} 
       & 1/2 & 2.53e-01 & - & 6.23e-01 & - &  6.73e-01 & -      \\
        & 1/4 & 1.23e-01 & 1.04 & 2.29e-01 & 1.45 &  2.60e-01 & 1.37      \\
        & 1/8 & 5.09e-02 & 1.27 & 1.90e-01 & 0.27 &  1.97e-01 & 0.40      \\
        & 1/16 & 1.33e-02 & 1.94 & 6.81e-02 & 1.48 &  6.94e-02 & 1.50      \\
        & 1/32 & 3.39e-03 & 1.97 & 2.41e-02 & 1.49 &  2.43e-02 & 1.51      \\
        & 1/64 & 8.55e-04 & 1.99 & 8.51e-03 & 1.50 &  8.55e-03 & 1.50      \\
        \hline
    \end{tabular}
    \caption{Example \ref{cdocp:ex1}: Errors and rates of convergence for $\bar{p}_h$ on $\O = [0,1]^2$ when $\eps = 10^{-9}$.}
    \label{sec:numresults:ex6.1:phtable-global}
\end{table}
\begin{table}[h]
    \centering
    \begin{tabular}{|c|c|cc|cc|cc|}
        \hline
        \multicolumn{1}{|c|}{}  
        & \multicolumn{1}{c|}{}
        & \multicolumn{2}{c|}{$\|\cdot\|_{L^2}$}
        & \multicolumn{2}{c|}{$\|\cdot\|_{1,\eps}$}
        & \multicolumn{2}{c|}{$\energy{\cdot}$}\\
        & $h$ & Error & Rate & Error & Rate & Error & Rate \\ 
        \hline
        \multirow{6}{*}{$\sigma_e=0$} 
       & 1/2 & 6.31e-02 & - & 1.00e-01 & - &  1.19e-01 & -      \\
        & 1/4 & 1.54e-02 & 2.03 & 3.82e-02 & 1.40 &  4.12e-02 & 1.53      \\
        & 1/8 & 4.63e-03 & 1.74 & 1.39e-02 & 1.46 &  1.47e-02 & 1.49      \\
        & 1/16 & 7.55e-04 & 2.62 & 2.83e-03 & 2.30 &  2.92e-03 & 2.33      \\
        & 1/32 & 1.50e-04 & 2.34 & 6.36e-04 & 2.15 &  6.54e-04 & 2.16      \\
        & 1/64 & 3.45e-05 & 2.11 & 1.74e-04 & 1.87 &  1.78e-04 & 1.88      \\
        \hline
        \hline
            \multirow{6}{*}{$\sigma_e=5$} 
        & 1/2 & 6.31e-02 & - & 1.00e-01 & - &  1.19e-01 & -      \\
        & 1/4 & 1.54e-02 & 2.03 & 3.82e-02 & 1.40 &  4.12e-02 & 1.53      \\
        & 1/8 & 4.63e-03 & 1.74 & 1.39e-02 & 1.46 &  1.47e-02 & 1.49      \\
        & 1/16 & 7.55e-04 & 2.62 & 2.83e-03 & 2.30 &  2.92e-03 & 2.33      \\
        & 1/32 & 1.50e-04 & 2.34 & 6.36e-04 & 2.15 &  6.54e-04 & 2.16      \\
        & 1/64 & 3.45e-05 & 2.11 & 1.74e-04 & 1.87 &  1.78e-04 & 1.88      \\
        \hline
    \end{tabular}
    \caption{Example \ref{cdocp:ex1}: Errors and rates of convergence for $\bar{y}_h$ on $\O = [0,1]^2$ when $\eps = 10^{-9}$.}
    \label{sec:numresults:ex6.1:yhtable-global}
\end{table}

\subsection{Example 2 (Boundary Layer \cite{liu2024multigrid})} \label{cdocp:ex2}
\par In this example, we solve the problem \eqref{eq:general} numerically using the DWDG scheme \eqref{eq:dgprob} on $[0,1]^2$, setting the parameters $\eps = 10^{-9}$, $\bm \zeta = [\sfrac{\sqrt{2}}{2},\sfrac{\sqrt{2}}{2}]^t$, and $\gamma = 1$. The right-hand side data is constructed using \eqref{subeq:BSPP}, with the exact solutions specified as follows: $\ol{p} = \eta(1-x_1)\eta(1-x_2)$ and $\ol{y} = \eta(x_1)\eta(x_2)$, where 
\[
    \eta(z) = z^3 - \frac{e^{\frac{z-1}{\eps}} - e^{\frac{-1}{\eps}}}{1-e^{\frac{-1}{\eps}}}.
\]  

\par
\begin{figure}[h]
    \centering
    \caption{Example \ref{cdocp:ex2}: $\bar{p}$ (left) and $\bar{p}_h$ (right) for $h = \sfrac{1}{128}$.}
    \label{sec:numresults:ex6.2:figure-adj}
    \begin{minipage}{.365\textwidth}
    \hspace{-0.7in}
      \includegraphics[width=1.30\linewidth]{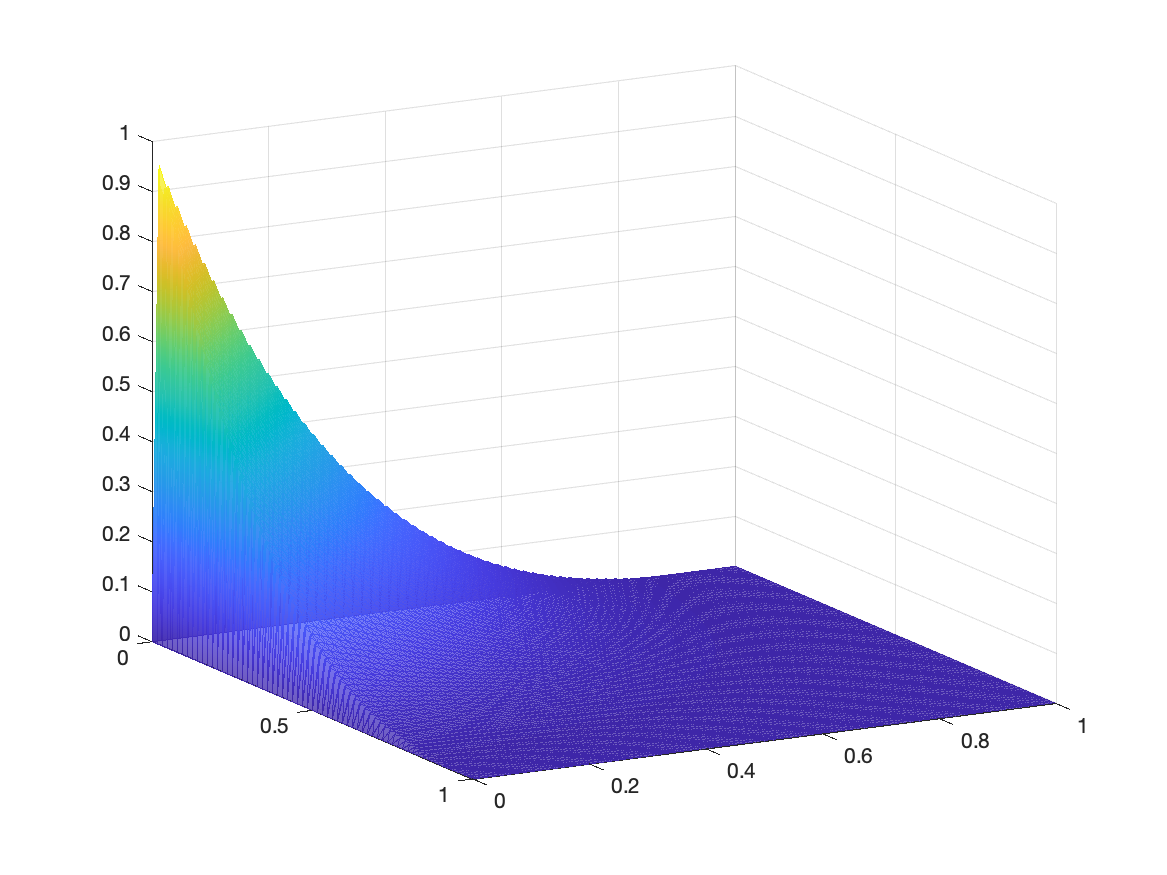}
    \end{minipage}%
    \begin{minipage}{.365\textwidth}
    \centering
      \includegraphics[width=1.30\linewidth]{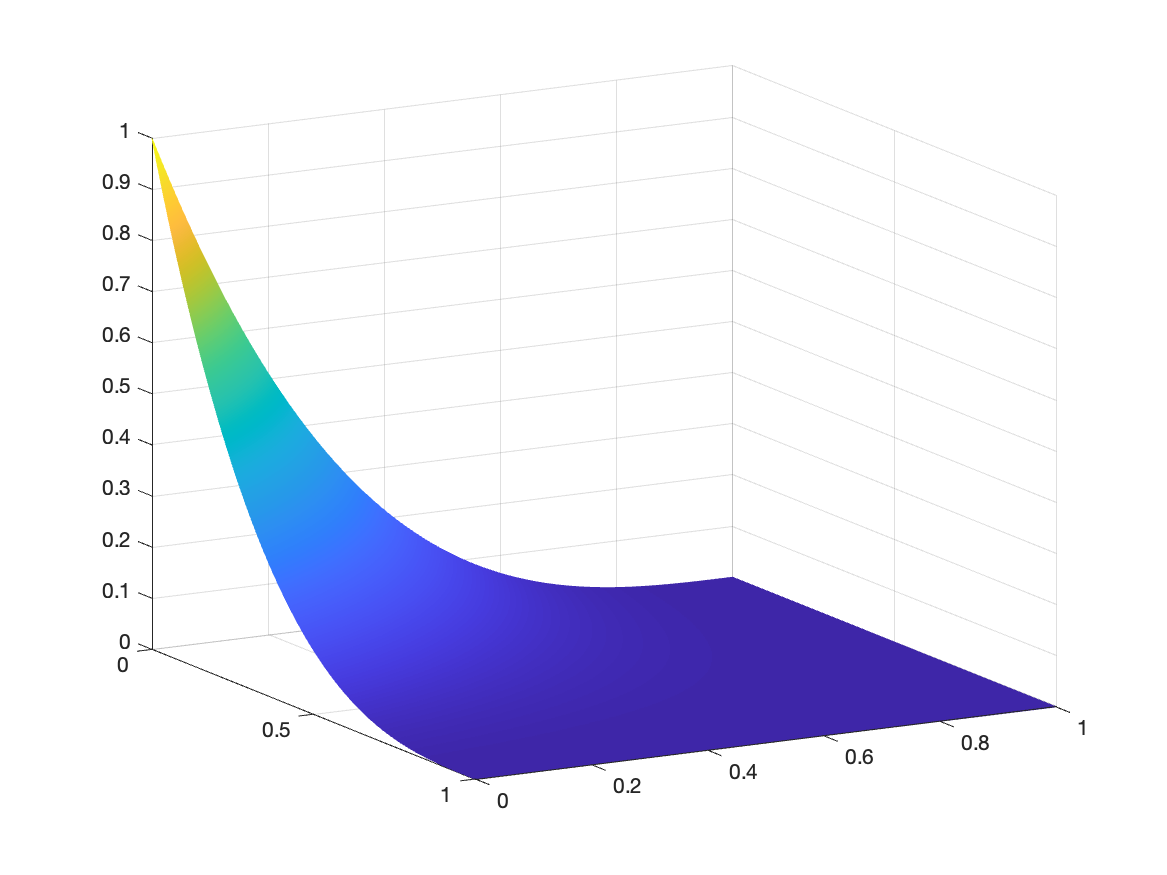}
    \end{minipage}
\end{figure}

\begin{figure}[h]
    \centering
    \caption{Example \ref{cdocp:ex2}: $\bar{y}$ (left) and $\bar{y}_h$ (right) for $h = \sfrac{1}{128}$.}
    \label{sec:numresults:ex6.2:figure-state}
    \begin{minipage}{.365\textwidth}
    \hspace{-0.7in}
      \includegraphics[width=1.30\linewidth]{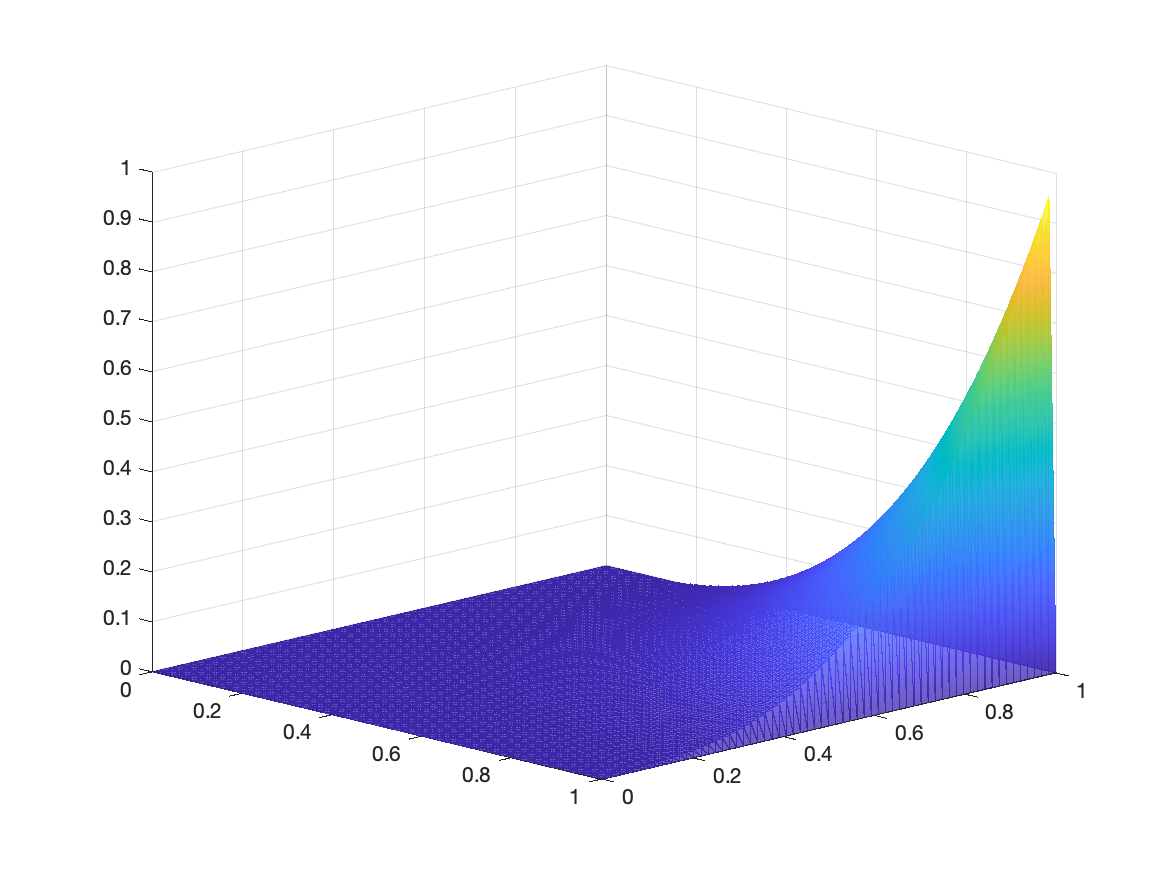}
    \end{minipage}%
    \begin{minipage}{.365\textwidth}
    \centering
      \includegraphics[width=1.30\linewidth]{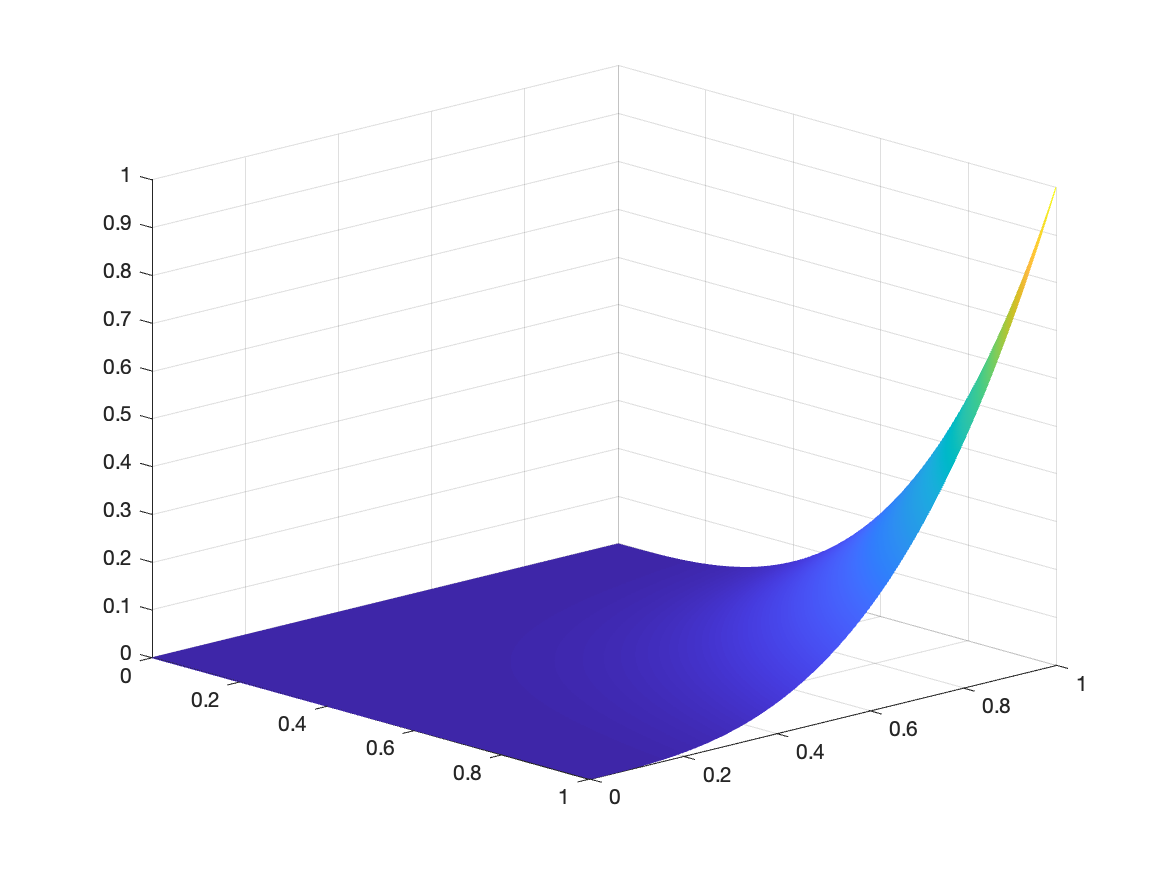}
    \end{minipage}
\end{figure}

 The exact solutions $\ol{p}$ and $\ol{y}$ display boundary layers near $(x_1, x_2) = (0, 0)$ and $(x_1, x_2) = (1, 1)$, as depicted in Figures \ref{sec:numresults:ex6.2:figure-adj} and \ref{sec:numresults:ex6.2:figure-state}. These figures also present the corresponding numerical solutions $\ol{p}_h$ and $\ol{y}_h$. It is evident that the numerical solutions $\ol{p}_h$ and $\ol{y}_h$ fail to capture the boundary layers, a result of the weak imposition of the boundary conditions.  

\par As a consequence, while the numerical method achieves a convergence rate of $O(h^2)$ in the $L^2$ norm, there is no observed convergence in the $\energy{\cdot}$ norm. This lack of convergence is documented in Tables \ref{sec:numresults:ex6.2:phtable-global} and \ref{sec:numresults:ex6.2:yhtable-global}.
\begin{table}[h]
    \centering
    \begin{tabular}{|c|c|cc|cc|cc|}
        \hline
        \multicolumn{1}{|c|}{}  
        & \multicolumn{1}{c|}{}
        & \multicolumn{2}{c|}{$\|\cdot\|_{L^2}$}
        & \multicolumn{2}{c|}{$\|\cdot\|_{1,\eps}$}
        & \multicolumn{2}{c|}{$\energy{\cdot}$}\\
        & $h$ & Error & Rate & Error & Rate & Error & Rate \\ 
        \hline
        \multirow{6}{*}{$\sigma_e=0$} 
        & 1/2 & 3.94e-02 & - & 0.326 & - &  0.329 & -      \\
        & 1/4 & 9.84e-03 & 2.00 & 0.320 & 0.027 &  0.320 & 0.04      \\
        & 1/8 & 2.65e-03 & 1.89 & 0.318 & 0.009 &  0.318 & 0.009      \\
        & 1/16 & 7.00e-04 & 1.92 & 0.317 & 0.001 &  0.317 & 0.001      \\
        & 1/32 & 1.80e-04 & 1.96 & 0.317 & 0.0002 &  0.317 & 0.0002      \\
        & 1/64 & 4.56e-05 & 1.98 & 0.317 & 2.75e-05 &  0.317 & 2.77e-05      \\
        \hline
        \hline
            \multirow{6}{*}{$\sigma_e=5$} 
       & 1/2 & 3.94e-02 & - & 0.326 & - &  0.329 & -      \\
        & 1/4 & 9.84e-03 & 2.00 & 0.320 & 0.027 &  0.320 & 0.04      \\
        & 1/8 & 2.65e-03 & 1.89 & 0.318 & 0.009 &  0.318 & 0.009      \\
        & 1/16 & 7.00e-04 & 1.92 & 0.317 & 0.001 &  0.317 & 0.001      \\
        & 1/32 & 1.80e-04 & 1.96 & 0.317 & 0.0002 &  0.317 & 0.0002      \\
        & 1/64 & 4.56e-05 & 1.98 & 0.317 & 2.75e-05 &  0.317 & 2.77e-05      \\
        \hline
    \end{tabular}
    \caption{Example \ref{cdocp:ex2}: Errors and rates of convergence for $\bar{p}_h$ on $\O = [0,1]^2$ when $\eps = 10^{-9}$.}
    \label{sec:numresults:ex6.2:phtable-global}
\end{table}
\begin{table}[h]
    \centering
    \begin{tabular}{|c|c|cc|cc|cc|}
        \hline
        \multicolumn{1}{|c|}{}  
        & \multicolumn{1}{c|}{}
        & \multicolumn{2}{c|}{$\|\cdot\|_{L^2}$}
        & \multicolumn{2}{c|}{$\|\cdot\|_{1,\eps}$}
        & \multicolumn{2}{c|}{$\energy{\cdot}$}\\
        & $h$ & Error & Rate & Error & Rate & Error & Rate \\ 
        \hline
        \multirow{6}{*}{$\sigma_e=0$} 
        & 1/2 & 3.76e-02 & - & 0.325 & - &  0.327 & -      \\
        & 1/4 & 9.78e-03 & 1.94 & 0.320 & 0.02 &  0.320 & 0.03      \\
        & 1/8 & 2.64e-03 & 1.89 & 0.318 & 0.009 &  0.318 & 0.009      \\
        & 1/16 & 6.98e-04 & 1.92 & 0.317 & 0.001 &  0.317 & 0.002      \\
        & 1/32 & 1.80e-04 & 1.96 & 0.317 & 0.0002 &  0.317 & 0.0002      \\
        & 1/64 & 4.55e-05 & 1.98 & 0.317 & 2.75e-05 &  0.317 & 2.77e-05      \\
        \hline
        \hline
            \multirow{6}{*}{$\sigma_e=5$} 
        & 1/2 & 3.76e-02 & - & 0.325 & - &  0.327 & -      \\
        & 1/4 & 9.78e-03 & 1.94 & 0.320 & 0.02 &  0.320 & 0.03      \\
        & 1/8 & 2.64e-03 & 1.89 & 0.318 & 0.009 &  0.318 & 0.009      \\
        & 1/16 & 6.98e-04 & 1.92 & 0.317 & 0.001 &  0.317 & 0.002      \\
        & 1/32 & 1.80e-04 & 1.96 & 0.317 & 0.0002 &  0.317 & 0.0002      \\
        & 1/64 & 4.55e-05 & 1.98 & 0.317 & 2.80e-05 &  0.317 & 2.77e-05      \\
        \hline
    \end{tabular}
    \caption{Example \ref{cdocp:ex2}: Errors and rates of convergence for $\bar{y}_h$ on $\O = [0,1]^2$ when $\eps = 10^{-9}$.}
    \label{sec:numresults:ex6.2:yhtable-global}
\end{table}

\par Alternatively, this example also demonstrates the advantages of the DWDG scheme \eqref{eq:dg} for the optimal control problem, particularly in the convection-dominated case where the exact solutions $(\ol{p},\ol{y})$ exhibit boundary layers. Despite the presence of boundary layers in the exact solutions, the numerical solutions $(\bar{p}_h, \bar{y}_h)$ remain unaffected in regions away from these layers, where the solutions are smooth (see Figures \ref{sec:numresults:ex6.2:figure-adj} and \ref{sec:numresults:ex6.2:figure-state}). This robustness is attributed not only to the weak enforcement of boundary conditions, a key feature of DG methods, but also to the dual-wind construction of the diffusion operator. In particular, DWDG uses left- and right-sided discrete gradients to mimic the continuous differential structure and provides a stable treatment of diffusion, which avoids the need to tune an interior-penalty parameter. 

\par In contrast to stabilized methods such as SUPG, for which strongly imposed boundary conditions together with unresolved boundary or interior layers can pollute the local accuracy of the discrete state and adjoint in otherwise smooth subregions~\cite{heinkenschloss2010local}, the DWDG scheme retains accuracy away from the layers. Specifically, in the interior regions where the exact solutions are smooth, the scheme \eqref{eq:dg} achieves a local convergence rate of $O(h^{\frac32})$ for the numerical state and adjoint solutions, effectively approximating the exact state and adjoint; see Tables \ref{sec:numresults:ex6.2:phtable-local} and \ref{sec:numresults:ex6.2:yhtable-local}. 

\begin{table}[h]
    \centering
    \begin{tabular}{|c|c|cc|cc|cc|}
        \hline
        \multicolumn{1}{|c|}{}  
        & \multicolumn{1}{c|}{}
        & \multicolumn{2}{c|}{$\|\cdot\|_{L^2}$}
        & \multicolumn{2}{c|}{$\|\cdot\|_{1,\eps}$}
        & \multicolumn{2}{c|}{$\energy{\cdot}$}\\
        & $h$ & Error & Rate & Error & Rate & Error & Rate \\ 
        \hline
        \multirow{3}{*}{$\sigma_e=0$} 
        & 1/16 & 1.62e-04 & - & 1.64e-03 & - &  1.65e-03 & -      \\
        & 1/32 & 4.20e-05 & 1.95 & 5.70e-04 & 1.53 &  5.72e-04 & 1.53      \\
        & 1/64 & 1.07e-05 & 1.97 & 2.00e-04 & 1.51 &  2.00e-04  & 1.51      \\
        \hline
        \hline
            \multirow{3}{*}{$\sigma_e=5$} 
        & 1/16 & 1.62e-04 & - & 1.64e-03 & - &  1.65e-03 & -      \\
        & 1/32 & 4.20e-05 & 1.95 & 5.70e-04 & 1.53 &  5.72e-04 & 1.53      \\
        & 1/64 & 1.07e-05 & 1.97 & 2.00e-04 & 1.51 &  2.00e-04  & 1.51      \\
        \hline
    \end{tabular}
    \caption{Example \ref{cdocp:ex2}: Errors and rates of convergence for $\bar{p}_h$ on $\O = [0.25,0.75]^2$ when $\eps = 10^{-9}$.}
    \label{sec:numresults:ex6.2:phtable-local}
\end{table}
\begin{table}[h]
    \centering
    \begin{tabular}{|c|c|cc|cc|cc|}
        \hline
        \multicolumn{1}{|c|}{}  
        & \multicolumn{1}{c|}{}
        & \multicolumn{2}{c|}{$\|\cdot\|_{L^2}$}
        & \multicolumn{2}{c|}{$\|\cdot\|_{1,\eps}$}
        & \multicolumn{2}{c|}{$\energy{\cdot}$}\\
        & $h$ & Error & Rate & Error & Rate & Error & Rate \\ 
        \hline
        \multirow{3}{*}{$\sigma_e=0$} 
        & 1/16 & 1.62e-04 & - & 1.66e-03 & - &  1.66e-03 & -     \\
        & 1/32 & 4.20e-05 & 1.95 & 5.70e-04 & 1.53 &  5.73e-04 & 1.53      \\
        & 1/64 & 1.07e-05 & 1.98 & 2.00e-04 & 1.51 &  2.00e-04  & 1.51      \\
        \hline
        \hline
            \multirow{3}{*}{$\sigma_e=5$} 
        & 1/16 & 1.62e-04 & - & 1.66e-03 & - &  1.66e-03 & -      \\
        & 1/32 & 4.19e-05 & 1.95 & 5.72e-04 & 1.53 &  5.74e-04 & 1.54      \\
        & 1/64 & 1.07e-05 & 1.98 & 2.00e-04 & 1.52 &  2.00e-04  & 1.52      \\
        \hline
    \end{tabular}
    \caption{Example \ref{cdocp:ex2}: Errors and rates of convergence for $\bar{y}_h$ on $\O = [0.25,0.75]^2$ when $\eps = 10^{-9}$.}
    \label{sec:numresults:ex6.2:yhtable-local}
\end{table}

\subsection{Example 3 (Interior Layer-Non-Homogeneous State \cite{liu2024multigrid})} \label{cdocp:ex4}
\begin{figure}[H]
\centering
\caption{Example \ref{cdocp:ex4}: $\ol{p}$ (left) and $\ol{p}_h$ (right); $\eps = 10^{-9}$; $h = \sfrac{1}{32}$}
\label{sec:numresults:ex6.4:figure-adj}
\begin{minipage}{.365\textwidth}
    \hspace{-0.7in}
    \includegraphics[width=1.30\linewidth]{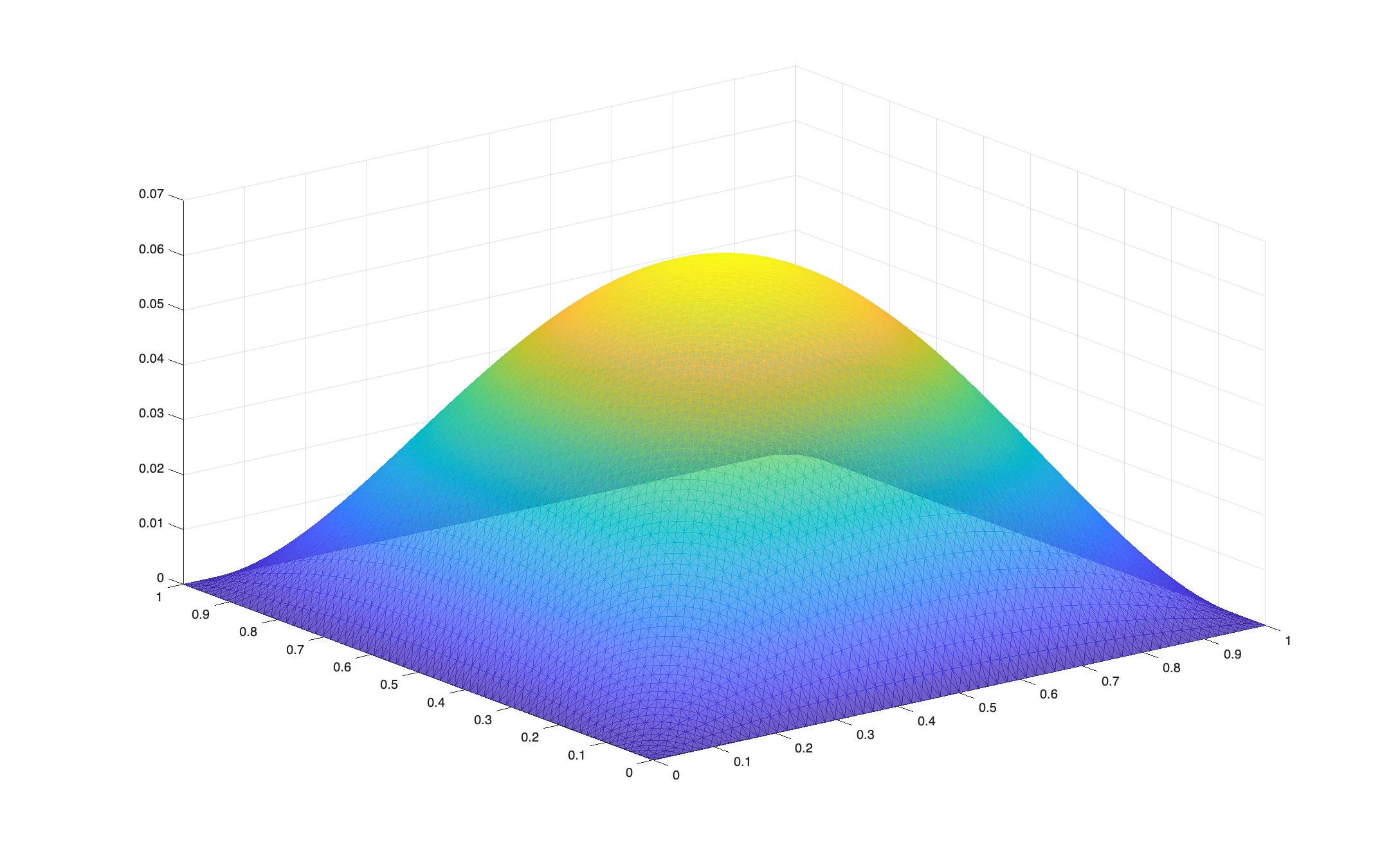}
\end{minipage}%
\begin{minipage}{.365\textwidth}
    \centering
    \includegraphics[width=1.30\linewidth]{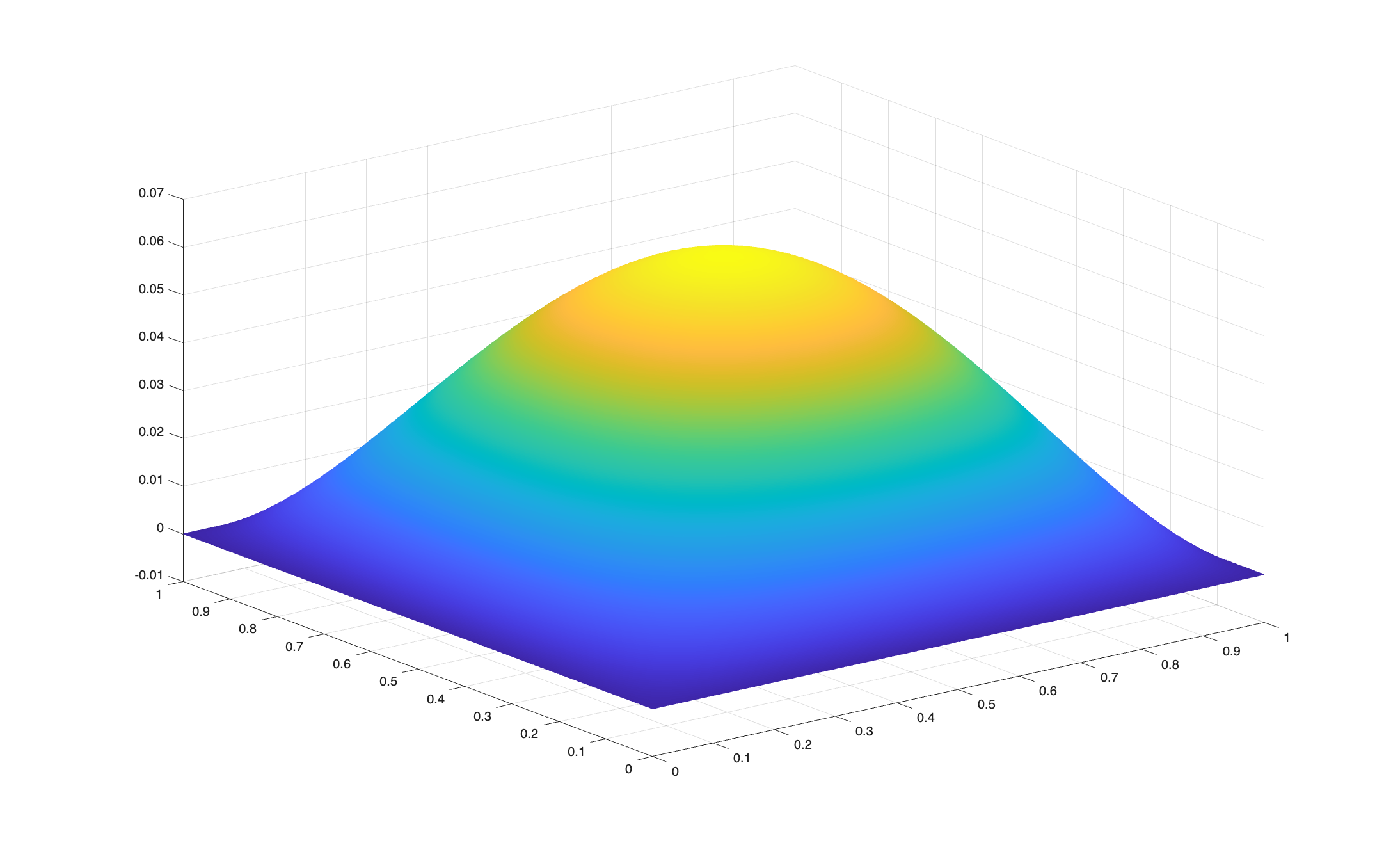}
\end{minipage}
\end{figure}

\begin{figure}[H]
    \centering
    \caption{Example \ref{cdocp:ex4}: $\ol{y}$ (left) and $\ol{y}_h$ (right); $\eps = 10^{-9}$; $h = \sfrac{1}{32}$}
      \label{sec:numresults:ex6.4:figure-state}
    \begin{minipage}{.365\textwidth}
    \hspace{-0.7in}
      \includegraphics[width=1.30\linewidth]{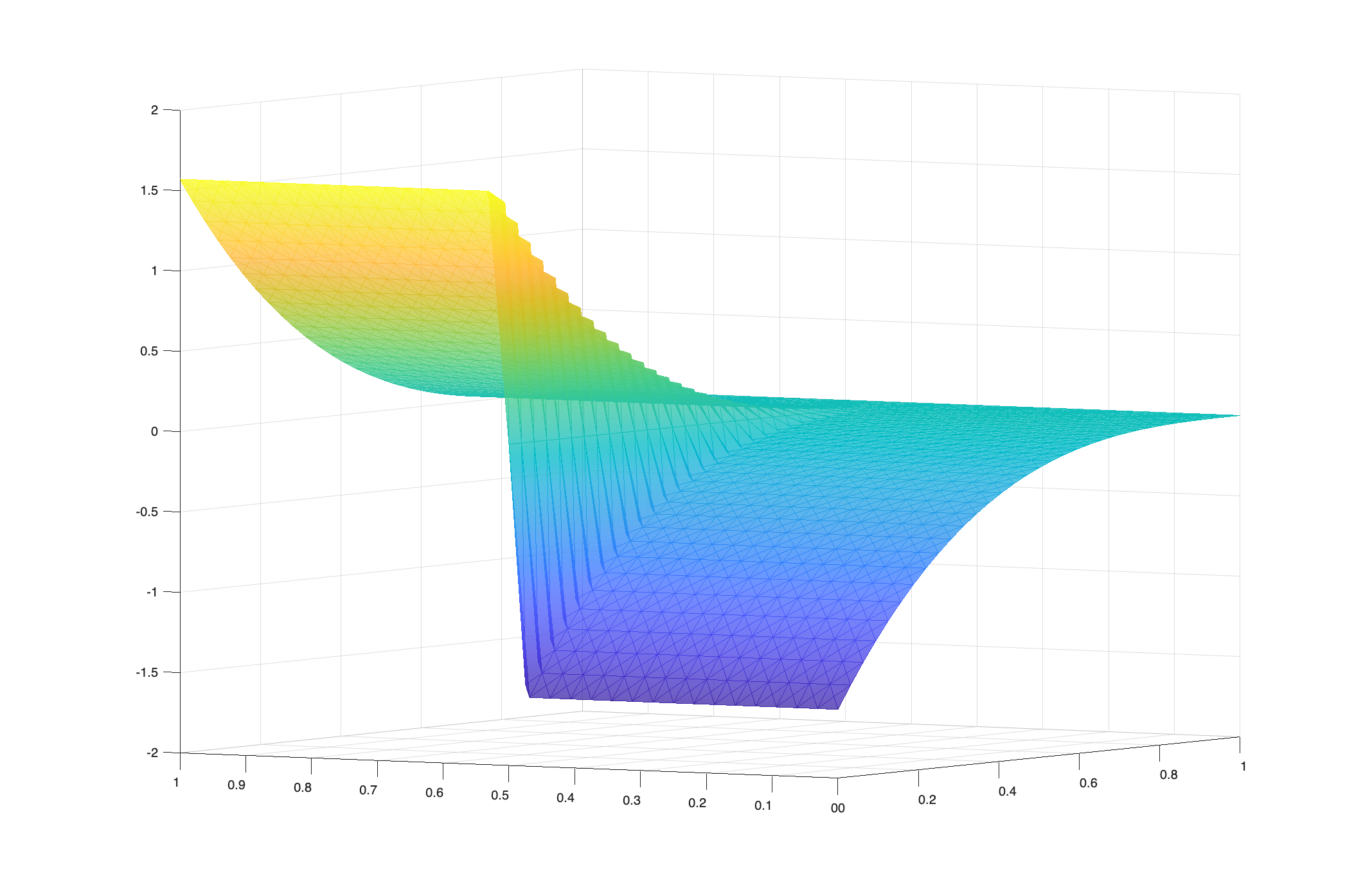}
    \end{minipage}%
    \begin{minipage}{.365\textwidth}
    \centering
      \includegraphics[width=1.30\linewidth]{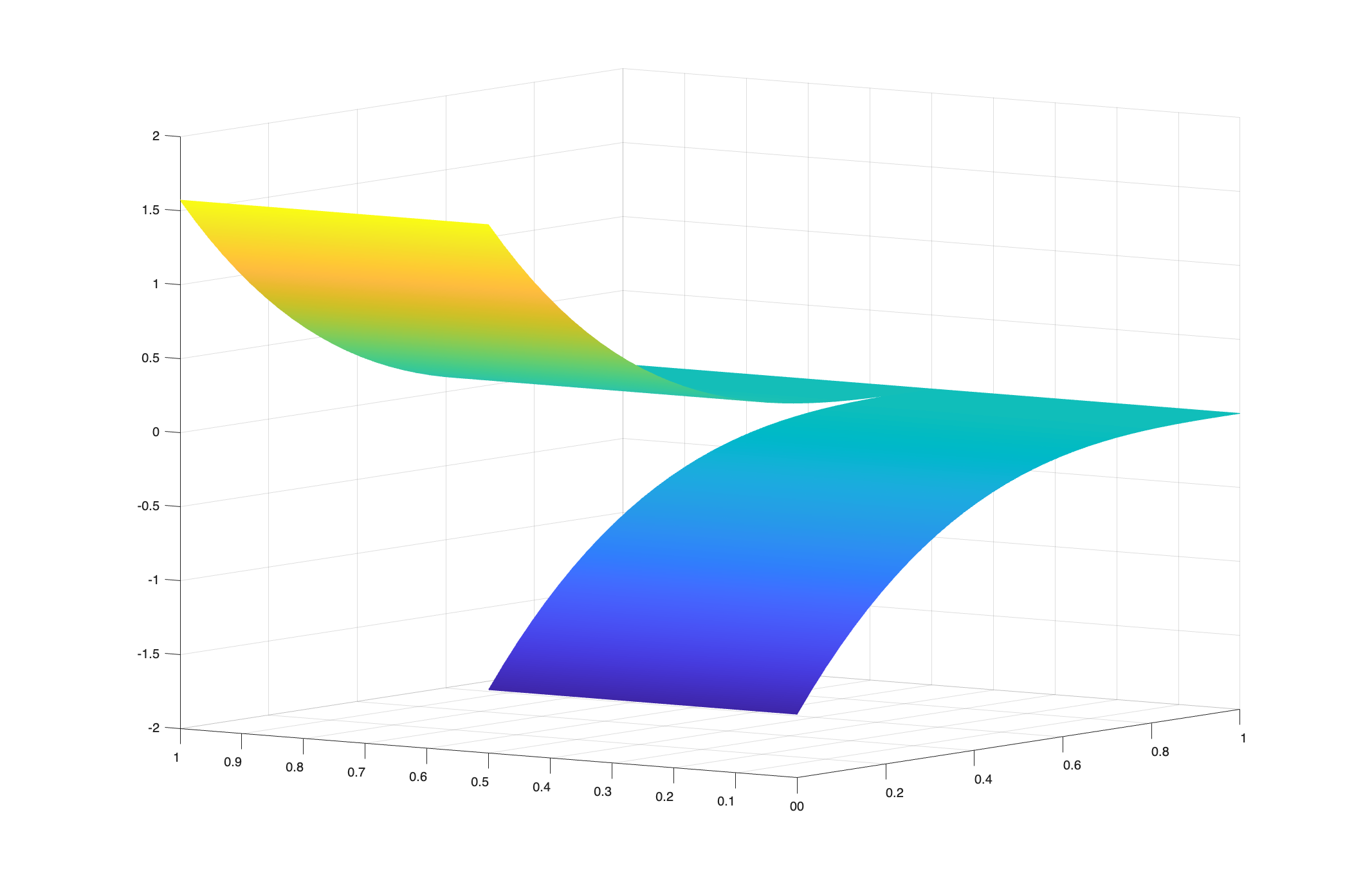}
    \end{minipage}
\end{figure}

For this validation study, we consider a manufactured example on the square domain
$\overline{\Omega} = [0,1]^2$. 
The exact solution pair $(\overline{p}, \overline{y}) \in H^1_0(\Omega) \times H^1(\Ome)$ is prescribed in order to assess the behavior of the numerical scheme in the presence of an interior layer; the plots of these functions are provided in Figures~\ref{sec:numresults:ex6.4:figure-adj} and~\ref{sec:numresults:ex6.4:figure-state}, respectively. The state is designed to contain a sharp variation along the line $x_2 = 0.5$, while the adjoint remains smooth across the domain. The width of the imposed interior layer in the vertical direction is controlled by~$\varepsilon$. The source term $f$ and associated data are then chosen so that $(\overline{p},\overline{y})$ satisfies the optimality conditions for the choice of parameters $\gamma = 1$, $\boldsymbol{\zeta} = [1,0]^t$, and diffusion coefficient $\varepsilon = 10^{-9}$.

The exact adjoint and state are given by
\begin{align*}
\overline{p}(x_1,x_2) &= x_1(1-x_1)\, x_2(1-x_2), \\[0.4em]
\overline{y}(x_1,x_2) &= (1 - x_1)^3 \,
\arctan\!\left( \frac{x_2 - 0.5}{\varepsilon} \right).
\end{align*}

In this example, the manufactured state $\bar{y}$ is does not vanish on the boundary. Thus, unlike Examples \ref{cdocp:ex1} and \ref{cdocp:ex2}, the state variable satisfies
\[
\ol{y}=g_y\quad\text{on }\partial\O,
\]
while the adjoint still satisfies
\[
\ol{p}=0\quad\text{on }\partial\O.
\]
The nonhomogeneous boundary condition $\bar{y}=g_y$ is imposed through the boundary terms in the DWDG discretization of the diffusive operator, together with the inflow boundary contribution arising from the upwind DG discretization of the convection term. The adjoint equation remains unchanged because $\bar{p}$ vanishes on $\partial\O$. This modified manufactured problem is used to test the behavior of the DWDG scheme for a state with an interior layer and nonzero boundary data.

Tables \ref{sec:numresults:ex6.4:yhtable-global} and \ref{sec:numresults:ex6.4:yhtable-local} summarize the convergence behavior of $\ol{y}_h$ toward $\ol{y}$ on the domains $[0,1]^2$ and $[0,1] \times [0,0.375]$, respectively. While the global error measured in the energy norm does not achieve optimal convergence, the local results clearly indicate a convergence rate of $O(h^{3/2})$. 
This demonstrates that the presence of the interior layer does not negatively impact the accuracy of the numerical solution in regions away from it.

Similarly, Tables \ref{sec:numresults:ex6.4:phtable-global} and \ref{sec:numresults:ex6.4:phtable-local} display the convergence of $\ol{p}_h$ to $\ol{p}$ on the same global and local domains. The numerical observations in global errors are consistent with Theorem~\ref{thm:dgesti}, confirming the robustness of the method. 

\begin{table}[h]
    \centering
    \begin{tabular}{|c|c|cc|cc|cc|}
        \hline
        \multicolumn{1}{|c|}{}  
        & \multicolumn{1}{c|}{}
        & \multicolumn{2}{c|}{$\|\cdot\|_{L^2}$}
        & \multicolumn{2}{c|}{$\|\cdot\|_{1,\eps}$}
        & \multicolumn{2}{c|}{$\energy{\cdot}$}\\
        & $h$ & Error & Rate & Error & Rate & Error & Rate \\ 
        \hline
        \multirow{6}{*}{$\sigma_e=0$} 
        & 1/4  & 2.06e-02    & --  & 1.00e-01    & --  & 1.02e-01    & -- \\
        & 1/8  & 5.84e-03    & 1.82  & 3.67e-02    & 1.45  & 3.71e-02    & 1.46    \\
        & 1/16 & 1.53e-03    & 1.93  & 1.31e-02    & 1.48  & 1.32e-02    & 1.49    \\
        & 1/32 & 3.93e-04    & 1.97  & 4.70e-03    & 1.48  & 4.71e-03    & 1.49    \\
        & 1/64 & 9.92e-05    & 1.98  & 1.81e-03    & 1.38  & 1.81e-03    & 1.38    \\
        \hline

        \hline
            \multirow{6}{*}{$\sigma_e=5$} 
        & 1/4  & 2.06e-02    & --  & 1.00e-01    & --  & 1.02e-01    & -- \\
        & 1/8  & 5.84e-03    & 1.82  & 3.67e-02    & 1.45  & 3.71e-02    & 1.46    \\
        & 1/16 & 1.53e-03    & 1.93  & 1.31e-02    & 1.48  & 1.32e-02    & 1.49    \\
        & 1/32 & 3.93e-04    & 1.97  & 4.71e-03    & 1.48  & 4.72e-03    & 1.49    \\
        & 1/64 & 9.92e-05    & 1.98  & 1.87e-03    & 1.33  & 1.87e-03    & 1.33    \\
        \hline

    \end{tabular}
    \caption{Example \ref{cdocp:ex4}: Errors and rates of convergence for $\ol{y}_h$ on $\O = [0,1]^2$ when $\eps = 10^{-9}$.}
    \label{sec:numresults:ex6.4:yhtable-global}
\end{table}

\begin{table}[h]
    \centering
    \begin{tabular}{|c|c|cc|cc|cc|}
        \hline
        \multicolumn{1}{|c|}{}  
        & \multicolumn{1}{c|}{}
        & \multicolumn{2}{c|}{$\|\cdot\|_{L^2}$}
        & \multicolumn{2}{c|}{$\|\cdot\|_{1,\eps}$}
        & \multicolumn{2}{c|}{$\energy{\cdot}$}\\
        & $h$ & Error & Rate & Error & Rate & Error & Rate \\ 
        \hline
        \multirow{3}{*}{$\sigma_e=0$} 
        & 1/16  & 2.41e-04 & - & 2.86e-03 & - & 2.87e-03 & - \\
        & 1/32 & 6.08e-05 & 1.99 & 1.01e-03 & 1.50 & 1.01e-03 & 1.50 \\
        & 1/64 & 1.53e-05 & 1.99 & 3.58e-04 & 1.50 & 3.59e-04 & 1.50 \\
        \hline
        \hline
            \multirow{3}{*}{$\sigma_e=5$} 
       & 1/16  & 2.41e-04 & - & 2.86e-03 & - & 2.87e-03 & - \\
        & 1/32 & 6.08e-05 & 1.99 & 1.01e-03 & 1.50 & 1.01e-03 & 1.50 \\
        & 1/64 & 1.53e-05 & 1.99 & 3.58e-04 & 1.50 & 3.59e-04 & 1.50 \\
        \hline
    \end{tabular}
    \caption{Example \ref{cdocp:ex4}: Errors and rates of convergence for $\ol{y}_h$ on $\O = [0,1] \times [0,0.375]$ when $\eps = 10^{-9}$.}
    \label{sec:numresults:ex6.4:yhtable-local}
\end{table}

\begin{table}[h]
    \centering
    \begin{tabular}{|c|c|cc|cc|cc|}
        \hline
        \multicolumn{1}{|c|}{}  
        & \multicolumn{1}{c|}{}
        & \multicolumn{2}{c|}{$\|\cdot\|_{L^2}$}
        & \multicolumn{2}{c|}{$\|\cdot\|_{1,\eps}$}
        & \multicolumn{2}{c|}{$\energy{\cdot}$}\\
        & $h$ & Error & Rate & Error & Rate & Error & Rate \\ 
        \hline
        \multirow{6}{*}{$\sigma_e=0$}
        &  1/4 & 4.11e-03 & - & 1.09e-02 & - & 1.17e-02 & - \\
        &  1/8 & 9.86e-04 & 2.06 & 3.59e-03 & 1.61 & 3.72e-03 & 1.65 \\
         & 1/16 & 2.44e-04 & 2.01 & 1.23e-03 & 1.55 & 1.25e-03 & 1.58 \\
         & 1/32 & 6.14e-05 & 1.99 & 4.28e-04 & 1.52 & 4.33e-04 & 1.53 \\
         & 1/64 & 1.55e-05 & 1.99 & 1.51e-04 & 1.51 & 1.52e-04 & 1.51 \\
        \hline
        \hline
            \multirow{6}{*}{$\sigma_e=5$} 
        &  1/4 & 4.11e-03 & - & 1.09e-02 & - & 1.17e-02 & - \\
        &  1/8 & 9.86e-04 & 2.06 & 3.59e-03 & 1.61 & 3.72e-03 & 1.65 \\
         & 1/16 & 2.44e-04 & 2.01 & 1.23e-03 & 1.55 & 1.25e-03 & 1.58 \\
         & 1/32 & 6.13e-05 & 1.99 & 4.28e-04 & 1.52 & 4.33e-04 & 1.53 \\
         & 1/64 & 1.55e-05 & 1.99 & 1.51e-04 & 1.51 & 1.52e-04 & 1.51 \\
        \hline
    \end{tabular}
    \caption{Example \ref{cdocp:ex4}: Errors and rates of convergence for $\ol{p}_h$ on $\O = [0,1]^2$ when $\eps = 10^{-9}$.}
    \label{sec:numresults:ex6.4:phtable-global}
\end{table}

\begin{table}[h]
    \centering
    \begin{tabular}{|c|c|cc|cc|cc|}
        \hline
        \multicolumn{1}{|c|}{}  
        & \multicolumn{1}{c|}{}
        & \multicolumn{2}{c|}{$\|\cdot\|_{L^2}$}
        & \multicolumn{2}{c|}{$\|\cdot\|_{1,\eps}$}
        & \multicolumn{2}{c|}{$\energy{\cdot}$}\\
        & $h$ & Error & Rate & Error & Rate & Error & Rate \\ 
        \hline
        \multirow{3}{*}{$\sigma_e=0$} 
        & 1/16 & 3.57e-05    & -  & 2.51e-04    & -  & 2.54e-04    & - \\
        & 1/32 & 9.29e-06    & 1.94  & 9.04e-05    & 1.48  & 9.09e-05    & 1.48 \\
        & 1/64 & 2.37e-06    & 1.97  & 3.22e-05    & 1.49  & 3.23e-05    & 1.49 \\
        \hline
        \hline
        \multirow{3}{*}{$\sigma_e=5$} 
         & 1/16 & 3.57e-05    & -  & 2.51e-04    & -  & 2.54e-04    & - \\
        & 1/32 & 9.29e-06    & 1.94  & 9.04e-05    & 1.48  & 9.09e-05    & 1.48 \\
        & 1/64 & 2.37e-06    & 1.97  & 3.22e-05    & 1.49  & 3.23e-05    & 1.49 \\
        \hline
    \end{tabular}
    \caption{Example \ref{cdocp:ex4}: Errors and rates of convergence for $\ol{p}_h$ on $\O = [0,1] \times [0,0.375]$ when $\eps = 10^{-9}$.}
    \label{sec:numresults:ex6.4:phtable-local}
\end{table}

\section{Conclusion}

In this paper, we developed and analyzed a dual-wind discontinuous Galerkin method for an elliptic optimal control problem governed by a convection-diffusion-reaction state equation. The problem was treated in the convection-dominated regime, where small diffusion may lead to sharp boundary or interior layers and standard discretization techniques can suffer from instability or reduced accuracy. Following an optimize-then-discretize approach, we first derived the continuous optimality system and eliminated the control variable to obtain a saddle-point formulation involving only the state and adjoint variables. To obtain a formulation that is better balanced with respect to the regularization parameter, we introduced a suitable scaling of the state and adjoint variables.

The proposed numerical method was constructed within the DG finite element calculus framework. In particular, the diffusion term was approximated using the dual-wind discontinuous Galerkin formulation, while the convection-reaction terms were treated using an upwind DG discretization. We established the stability and well-posedness of the resulting discrete saddle-point problem by proving a discrete inf-sup condition. In addition, we derived a priori error estimates in a mesh-dependent energy norm. For fixed regularization parameter, the analysis shows that the method achieves first-order convergence in diffusion-dominated regimes, order $h^{3/2}$ convergence in convection-dominated regimes, and second-order convergence in reaction-dominated regimes.

Several numerical experiments were presented to illustrate the theoretical results. For smooth solutions, the method exhibited the expected convergence behavior and concurred with the theoretical results in both the $L^2$ and energy-type norms. For examples involving boundary layers and interior layers, the global energy-norm convergence was influenced by the sharp layer structure, as expected in convection-dominated problems. 
Numerically we observe interior $O(h^{3/2})$ convergence, matching the global rate; a rigorous interior estimate is beyond the present scope (cf. \cite{leykekhman2012local}). 
These experiments confirm the robustness of the proposed method for convection-dominated optimal control problems, particularly in regions where the exact state and adjoint solutions remain smooth.

Future work will focus on extending the present analysis in several directions. One natural direction is the development of adaptive mesh refinement strategies capable of resolving boundary and interior layers more efficiently. Another important direction is the design and analysis of efficient solvers and preconditioners for the resulting coupled saddle-point systems \cite{liu2024robust,liu2025balancing,liu2026convergence}. It would also be interesting to extend the dual-wind DG framework to time-dependent optimal control problems, nonlinear state equations, and state-constrained problems \cite{liu2024discontinuous,brenner2023multigrid,brenner2021p1}. Such extensions would further broaden the applicability of the method to convection-dominated PDE-constrained optimization problems arising in scientific and engineering applications.
\\

\noindent{\bf Acknowledgments}: Lewis was partially supported by an AMS-Simons Research Enhancement Grant for PUI faculty.
\\

\noindent{\bf Conflict of Interest}: The authors declare no conflicts of interest.
\\

\noindent{\bf Data Availability Statement}: The data that support the findings of this study are available from the corresponding author upon reasonable request.
\\

\noindent{\bf AI Statement}: The authors acknowledge the use of AI
to check the mathematical notation of the manuscript for typographical issues, and to assist with formatting the manuscript and references. All mathematical content and ideas in this work, including the methods, results, and proofs, are solely those of the authors. All AI-generated suggestions were reviewed, verified, and revised by the authors, who take full responsibility for the accuracy and integrity of the work.

\bibliographystyle{plain}
\bibliography{references}

@misc{liu2025balancing,
  author       = {Liu, S. and Zhang, J.},
  title        = {A balancing domain decomposition by constraints preconditioner for a hybridizable discontinuous {Galerkin} discretization of an elliptic optimal control problem},
  howpublished = {arXiv preprint arXiv:2504.02072},
  year         = {2025}
}

@article{liu2026convergence,
  author  = {Liu, S. and Zhang, J.},
  title   = {Convergence analysis of a balancing domain decomposition method for an elliptic optimal control problem with {HDG} discretizations},
  journal = {ESAIM: Mathematical Modelling and Numerical Analysis},
  volume  = {60},
  number  = {2},
  pages   = {981--1019},
  year    = {2026}
}

@article{gong2022optimal,
  author  = {Gong, W. and Tan, Z. and Zhou, Z.},
  title   = {Optimal convergence of finite element approximation to an optimization problem with {PDE} constraint},
  journal = {Inverse Problems},
  volume  = {38},
  number  = {4},
  pages   = {045004},
  year    = {2022}
}

@article{gaspoz2020quasi,
  author  = {Gaspoz, F. and Kreuzer, C. and Veeser, A. and Wollner, W.},
  title   = {Quasi-best approximation in optimization with {PDE} constraints},
  journal = {Inverse Problems},
  volume  = {36},
  number  = {1},
  pages   = {014004},
  year    = {2020}
}

@article{hinze2005variational,
  author  = {Hinze, M.},
  title   = {A variational discretization concept in control constrained optimization: the linear-quadratic case},
  journal = {Computational Optimization and Applications},
  volume  = {30},
  number  = {1},
  pages   = {45--61},
  year    = {2005}
}

@article{leykekhman2011commutative,
  author  = {Leykekhman, D.},
  title   = {Investigation of commutative properties of discontinuous {Galerkin} methods in {PDE} constrained optimal control problems},
  journal = {Journal of Scientific Computing},
  volume  = {53},
  number  = {3},
  pages   = {483--511},
  year    = {2012}
}

@article{boyana2025convergence,
  author  = {Boyana, S. B. and Lewis, T. and Liu, S. and Zhang, Y.},
  title   = {Convergence analysis of a dual-wind discontinuous {Galerkin} method for an elliptic optimal control problem with control constraints},
  journal = {Results in Applied Mathematics},
  volume  = {27},
  pages   = {100624},
  year    = {2025}
}

@article{OCP_wellposednes_becker2007optimal,
  author  = {Becker, R. and Vexler, B.},
  title   = {Optimal control of the convection--diffusion equation using stabilized finite element methods},
  journal = {Numerische Mathematik},
  volume  = {106},
  number  = {3},
  pages   = {349--367},
  year    = {2007}
}

@article{boyana2024convergence,
  author  = {Boyana, S. B. and Lewis, T. and Liu, S. and Zhang, Y.},
  title   = {Convergence analysis of novel discontinuous {Galerkin} methods for a convection dominated problem},
  journal = {Computers \& Mathematics with Applications},
  volume  = {175},
  pages   = {224--235},
  year    = {2024}
}

@article{EDGESTAB:barrenechea2017edge,
  author  = {Barrenechea, G. R. and Burman, E. and Karakatsani, F.},
  title   = {Edge-based nonlinear diffusion for finite element approximations of convection--diffusion equations and its relation to algebraic flux-correction schemes},
  journal = {Numerische Mathematik},
  volume  = {135},
  number  = {2},
  pages   = {521--545},
  year    = {2017}
}

@article{EDGESTAB:burman2004edge,
  author  = {Burman, E. and Hansbo, P.},
  title   = {Edge stabilization for {Galerkin} approximations of convection--diffusion--reaction problems},
  journal = {Computer Methods in Applied Mechanics and Engineering},
  volume  = {193},
  number  = {15-16},
  pages   = {1437--1453},
  year    = {2004}
}

@article{SOLD:john2007spurious,
  author  = {John, V. and Knobloch, P.},
  title   = {On spurious oscillations at layers diminishing ({SOLD}) methods for convection--diffusion equations: Part {I} -- {A} review},
  journal = {Computer Methods in Applied Mechanics and Engineering},
  volume  = {196},
  number  = {17-20},
  pages   = {2197--2215},
  year    = {2007}
}

@article{SOLD:john2008spurious,
  author  = {John, V. and Knobloch, P.},
  title   = {On spurious oscillations at layers diminishing ({SOLD}) methods for convection--diffusion equations: Part {II} -- {A}nalysis for {$P_1$} and {$Q_1$} finite elements},
  journal = {Computer Methods in Applied Mechanics and Engineering},
  volume  = {197},
  number  = {21-24},
  pages   = {1997--2014},
  year    = {2008}
}

@article{liu2024multigrid,
  author  = {Liu, S. and Simoncini, V.},
  title   = {Multigrid preconditioning for discontinuous {Galerkin} discretizations of an elliptic optimal control problem with a convection-dominated state equation},
  journal = {Journal of Scientific Computing},
  volume  = {101},
  number  = {3},
  pages   = {79},
  year    = {2024}
}

@article{knobloch2009local,
  author  = {Knobloch, P. and Lube, G.},
  title   = {Local projection stabilization for advection--diffusion--reaction problems: {O}ne-level vs. two-level approach},
  journal = {Applied Numerical Mathematics},
  volume  = {59},
  number  = {12},
  pages   = {2891--2907},
  year    = {2009}
}

@article{knobloch2010generalization,
  author  = {Knobloch, P.},
  title   = {A generalization of the local projection stabilization for convection--diffusion--reaction equations},
  journal = {SIAM Journal on Numerical Analysis},
  volume  = {48},
  number  = {2},
  pages   = {659--680},
  year    = {2010}
}

@article{liu2024robust,
  author  = {Liu, S.},
  title   = {Robust multigrid methods for discontinuous {G}alerkin discretizations of an elliptic optimal control problem},
  journal = {Computational Methods in Applied Mathematics},
  volume  = {25},
  number  = {1},
  pages   = {133--151},
  year    = {2025}
}

@article{liu2024discontinuous,
  author  = {Liu, S. and Tan, Z. and Zhang, Y.},
  title   = {Discontinuous {G}alerkin methods for an elliptic optimal control problem with a general state equation and pointwise state constraints},
  journal = {Journal of Computational and Applied Mathematics},
  volume  = {437},
  pages   = {115494},
  year    = {2024}
}

@article{feng2022dual,
  author  = {Feng, X. and Lewis, T. and Rapp, A.},
  title   = {Dual-wind discontinuous {G}alerkin methods for stationary {H}amilton--{J}acobi equations and regularized {H}amilton--{J}acobi equations},
  journal = {Communications on Applied Mathematics and Computation},
  volume  = {4},
  number  = {2},
  pages   = {563--596},
  year    = {2022}
}

@article{boyana2023convergence,
  author  = {Boyana, S. B. and Lewis, T. and Rapp, A. and Zhang, Y.},
  title   = {Convergence analysis of a symmetric dual-wind discontinuous {G}alerkin method for a parabolic variational inequality},
  journal = {Journal of Computational and Applied Mathematics},
  volume  = {422},
  pages   = {114922},
  year    = {2023}
}

@article{lewis2023consistency,
  author  = {Lewis, T. and Rapp, A. and Zhang, Y.},
  title   = {Consistency results for the dual-wind discontinuous {G}alerkin method},
  journal = {Journal of Computational and Applied Mathematics},
  volume  = {431},
  pages   = {115257},
  year    = {2023}
}

@article{xu1999monotone,
  author  = {Xu, J. and Zikatanov, L.},
  title   = {A monotone finite element scheme for convection--diffusion equations},
  journal = {Mathematics of Computation},
  volume  = {68},
  number  = {228},
  pages   = {1429--1446},
  year    = {1999}
}

@article{brooks1982streamline,
  author  = {Brooks, A. N. and Hughes, T. J. R.},
  title   = {Streamline upwind/{P}etrov--{G}alerkin formulations for convection dominated flows with particular emphasis on the incompressible {N}avier--{S}tokes equations},
  journal = {Computer Methods in Applied Mechanics and Engineering},
  volume  = {32},
  number  = {1-3},
  pages   = {199--259},
  year    = {1982}
}

@book{rooscdr,
  author    = {Roos, H.-G. and Stynes, M. and Tobiska, L.},
  title     = {Robust Numerical Methods for Singularly Perturbed Differential Equations: Convection--Diffusion--Reaction and Flow Problems},
  series    = {Springer Series in Computational Mathematics},
  volume    = {24},
  edition   = {Second},
  publisher = {Springer-Verlag},
  address   = {Berlin},
  year      = {2008}
}

@article{lewis2020convergence,
  author  = {Lewis, T. and Rapp, A. and Zhang, Y.},
  title   = {Convergence analysis of symmetric dual-wind discontinuous {G}alerkin approximation methods for the obstacle problem},
  journal = {Journal of Mathematical Analysis and Applications},
  volume  = {485},
  number  = {2},
  pages   = {123840},
  year    = {2020}
}

@article{feng2016discontinuous,
  author  = {Feng, X. and Lewis, T. and Neilan, M.},
  title   = {Discontinuous {G}alerkin finite element differential calculus and applications to numerical solutions of linear and nonlinear partial differential equations},
  journal = {Journal of Computational and Applied Mathematics},
  volume  = {299},
  pages   = {68--91},
  year    = {2016}
}

@article{lewis2014convergence,
  author  = {Lewis, T. and Neilan, M.},
  title   = {Convergence analysis of a symmetric dual-wind discontinuous {G}alerkin method},
  journal = {Journal of Scientific Computing},
  volume  = {59},
  pages   = {602--625},
  year    = {2014}
}

@article{brenner2023multigrid,
  author  = {Brenner, S. C. and Liu, S. and Sung, L.-Y.},
  title   = {Multigrid methods for an elliptic optimal control problem with pointwise state constraints},
  journal = {Results in Applied Mathematics},
  volume  = {17},
  pages   = {100356},
  year    = {2023}
}

@article{ern2017finite,
  author  = {Ern, A. and Guermond, J.-L.},
  title   = {Finite element quasi-interpolation and best approximation},
  journal = {ESAIM: Mathematical Modelling and Numerical Analysis},
  volume  = {51},
  number  = {4},
  pages   = {1367--1385},
  year    = {2017}
}

@article{ciarlet2013analysis,
  author  = {Ciarlet, P.},
  title   = {Analysis of the {S}cott--{Z}hang interpolation in the fractional order {Sobolev} spaces},
  journal = {Journal of Numerical Mathematics},
  volume  = {21},
  number  = {3},
  pages   = {173--180},
  year    = {2013}
}

@book{di2011mathematical,
  author    = {Di Pietro, D. A. and Ern, A.},
  title     = {Mathematical Aspects of Discontinuous {G}alerkin Methods},
  series    = {Math{\'e}matiques \& Applications},
  volume    = {69},
  publisher = {Springer},
  address   = {Heidelberg},
  year      = {2011}
}

@article{brenner2021p1,
  author  = {Brenner, S. C. and Liu, S. and Sung, L.-Y.},
  title   = {A {${P}_1$} finite element method for a distributed elliptic optimal control problem with a general state equation and pointwise state constraints},
  journal = {Computational Methods in Applied Mathematics},
  volume  = {21},
  number  = {4},
  pages   = {777--790},
  year    = {2021}
}

@article{leykekhman2012local,
  author  = {Leykekhman, D. and Heinkenschloss, M.},
  title   = {Local error analysis of discontinuous {G}alerkin methods for advection-dominated elliptic linear-quadratic optimal control problems},
  journal = {SIAM Journal on Numerical Analysis},
  volume  = {50},
  number  = {4},
  pages   = {2012--2038},
  year    = {2012}
}

@article{Bab,
  author  = {Babu{\v{s}}ka, I.},
  title   = {The finite element method with {L}agrangian multipliers},
  journal = {Numerische Mathematik},
  volume  = {20},
  number  = {3},
  pages   = {179--192},
  year    = {1973}
}

@book{BS,
  author    = {Brenner, S. C. and Scott, L. R.},
  title     = {The Mathematical Theory of Finite Element Methods},
  series    = {Texts in Applied Mathematics},
  volume    = {15},
  edition   = {Third},
  publisher = {Springer},
  address   = {New York},
  year      = {2008}
}

@article{Brezzi,
  author  = {Brezzi, F.},
  title   = {On the existence, uniqueness and approximation of saddle-point problems arising from {Lagrangian} multipliers},
  journal = {Revue Fran{\c{c}}aise d'Automatique, Informatique, Recherche Op{\'e}rationnelle. Analyse Num{\'e}rique},
  volume  = {8},
  number  = {R2},
  pages   = {129--151},
  year    = {1974}
}

@book{Ciarlet,
  author    = {Ciarlet, P. G.},
  title     = {The Finite Element Method for Elliptic Problems},
  series    = {Studies in Mathematics and its Applications},
  volume    = {4},
  publisher = {North-Holland},
  address   = {Amsterdam},
  year      = {1978}
}

@book{Lions,
  author    = {Lions, J. L.},
  title     = {Optimal Control of Systems Governed by {Partial Differential Equations}},
  series    = {Grundlehren der {mathematischen} Wissenschaften},
  volume    = {170},
  publisher = {Springer-Verlag},
  address   = {Berlin},
  year      = {1971}
}

@book{Tro,
  author    = {Tr{\"o}ltzsch, F.},
  title     = {Optimal Control of {{Partial Differential Equations}}: Theory, Methods, and Applications},
  series    = {Graduate Studies in Mathematics},
  volume    = {112},
  publisher = {American Mathematical Society},
  address   = {Providence, RI},
  year      = {2010}
}

@article{heinkenschloss2010local,
  author  = {Heinkenschloss, M. and Leykekhman, D.},
  title   = {Local error estimates for {SUPG} solutions of advection-dominated elliptic linear-quadratic optimal control problems},
  journal = {SIAM Journal on Numerical Analysis},
  volume  = {47},
  number  = {6},
  pages   = {4607--4638},
  year    = {2010}
}

@article{xu2003some,
  author  = {Xu, J. and Zikatanov, L.},
  title   = {Some observations on {B}abu{\v s}ka and {B}rezzi theories},
  journal = {Numerische Mathematik},
  volume  = {94},
  number  = {1},
  pages   = {195--202},
  year    = {2003}
}

@article{brenner2020multigrid,
  author  = {Brenner, S. C. and Liu, S. and Sung, L.-Y.},
  title   = {Multigrid methods for saddle point problems: Optimality systems},
  journal = {Journal of Computational and Applied Mathematics},
  volume  = {372},
  pages   = {112733},
  year    = {2020}
}

@article{jeong2026monotone,
  author  = {Jeong, S. and Lee, S. and Liu, S.},
  title   = {A monotone finite element method for an elliptic distributed optimal control problem with a convection-dominated state equation},
  journal = {Journal of Computational and Applied Mathematics},
  pages   = {117959},
  year    = {2026}
}

\end{document}